\documentclass[12pt]{article}
\usepackage{fullpage,amsmath, amssymb, amsfonts, amsthm, mathrsfs,mathtools,enumerate, enumitem,indentfirst}
\usepackage{bbm}
\usepackage{booktabs}
\usepackage{float}
\usepackage{tikz}
\usetikzlibrary{arrows.meta}
\usepackage{xcolor}
\usepackage{braket}
\usepackage[ruled,lined]{algorithm2e}
\usepackage{textcomp}
\usepackage{centernot}
\usepackage[OT1]{fontenc}
\theoremstyle{definition}
\usepackage{hyperref}
\usepackage{cleveref}
\newtheorem{theorem}{Theorem}
\newtheorem{lemma}{Lemma}

\newtheorem{definition}{Definition}
\newtheorem{corollary}{Corollary}

\newtheorem{claim}{Claim}

\newtheorem{remark}[theorem]{Remark}

\crefname{assumption}{Assumption}{Assumptions}
\Crefname{assumption}{Assumption}{Assumptions}
\crefname{theorem}{Theorem}{Theorems}
\Crefname{theorem}{Theorem}{Theorems}
\crefname{figure}{Figure}{Figures}
\Crefname{figure}{Figure}{Figures}
\crefname{lemma}{Lemma}{Lemmas}
\Crefname{lemma}{Lemma}{Lemmas}
\crefname{proposition}{Proposition}{Propositions}
\Crefname{proposition}{Proposition}{Propositions}
\crefname{example}{Example}{Examples}
\Crefname{example}{Example}{Examples}
\crefname{corollary}{Corollary}{Corollaries}
\Crefname{corollary}{Corollary}{Corollaries}
\crefname{definition}{Definition}{Definitions}
\Crefname{definition}{Definition}{Definitions}
\crefname{section}{Section}{Sections}
\Crefname{section}{Section}{Sections}
\crefname{claim}{Claim}{Claims}
\Crefname{claim}{Claim}{Claims}
\crefname{remark}{Remark}{Remarks}
\Crefname{remark}{Remark}{Remarks}
\crefname{algorithm}{Algorithm}{Algorithms}
\Crefname{algorithm}{Algorithm}{Algorithms}
\crefname{criterion}{Criterion}{Criteria}
\Crefname{criterion}{Criterion}{Criteria}
\crefname{appendix}{Appendix}{Appendices}
\Crefname{appendix}{Appendix}{Appendices}

\title{Spectral Reverse Relative Entropy \\Inequalities on Compact Abelian Groups}
\author{
    Chun Hei Michael Shiu
    \thanks{These authors contributed equally to this work.} %
    \textsuperscript{,}%
    \thanks{Chun Hei Michael Shiu is with the Department of
    Electrical and Computer Engineering, University of British Columbia.}
    \and
    Chih Wei Ling
    \footnotemark[1] %
    \textsuperscript{,}%
    \thanks{Chih Wei Ling is with the School of Computer Science
    and Engineering, Hebrew University of Jerusalem.}
}

\date{\today}
\makeatletter
\newcommand{\skipitems}[1]{%
  \addtocounter{\@enumctr}{#1}%
}
\begin{document}
\maketitle

\begin{abstract}
Motivated by the recent work of Gavalakis et al.\ on entropy growth under convolution, 
we establish reverse relative entropy inequalities on compact metrizable Abelian groups. 
These inequalities address the complementary question of how much relative entropy with respect to Haar measure must remain after convolution.  
We first establish a lower bound on the relative entropy $D(f*g)$ in terms of the individual input relative entropies and the normalized spectral overlap of the input densities. 
Moreover, if both densities converge uniformly to the Haar density and their spectral overlap tends to \(\eta_0>0\), we prove that \(D(f*g)\sim 2\eta_0 D(f)D(g)\).
On connected groups, we further determine the sharp asymptotic coefficient in the lower bound as both input relative entropies vanish, subject to a fixed positive spectral overlap and a common positive lower bound on the densities. We next consider i.i.d.\ inputs with common density \(f\) on the \(d\)-dimensional torus. 
Under a fixed Sobolev energy bound of order \(s>0\), we establish a lower bound of the form \(D(f*f)\geq cD(f)^{2+d/(2s)}\) and prove that the exponent is optimal for every \(s>0\).
For \(s>d/2\), we also determine the sharp asymptotic constant. 
We then show why additional constraints are necessary. 
On every infinite compact metrizable Abelian group, the relative entropy of a self-convolution can be arbitrarily small even when the input relative entropy is held fixed at a sufficiently small positive value.
Finally, we apply our reverse inequalities to derive lower bounds on the end-to-end capacity of cascaded additive channels in terms of the individual channel capacities and the normalized spectral overlap of their noise densities.
\end{abstract}

\section{Introduction} \label{sec: introduction}

How close to uniform can the sum of two independent random variables be 
if their individual departures from uniformity are prescribed?
Even among compact Abelian groups, the answer depends on the underlying group.
Consider first the binary group \(\mathbb{Z}_2\).
For a bit \(X\), write \(b(X)=\Pr(X=0)-\Pr(X=1)\) for its bias.
If \(X\) and \(Y\) are independent bits, then
\[
    b(X\oplus Y)=b(X)b(Y).
\]
Two biased bits therefore have a biased sum modulo two.
On the circle \(\mathbb{T}=\mathbb{R}/\mathbb{Z}\), however,
two independent nonuniform random variables can have an exactly uniform sum modulo one.

To understand how addition affects uniformity, 
we first consider how entropy changes under addition.
In Euclidean space, Shannon's entropy power inequality (EPI) provides a lower bound on the differential entropy of the sum of two independent random vectors in terms of their individual differential entropies~\cite{shannon1948mathematical, stam1959some, blachman1965convolution, lieb1978proof, dembo1991information, rioul2017yet}.
On a compact metrizable Abelian group \(G\), entropy also provides a natural way to quantify departure from uniformity.
Indeed, when defined with respect to the normalized Haar measure \(\mu_G\), entropy attains its maximum value of zero at the uniform density \(1\).
It is therefore natural to measure how far a density \(f\) is from uniformity by how much its entropy falls short of this maximum. 
This difference, which we call the \emph{entropy deficit}, is precisely the relative entropy of \(f\) with respect to Haar measure,
\begin{equation}
    D(f) \triangleq \int_G f\log f\,d\mu_G=-h_G(f).
\end{equation}
For independent \(G\)-valued inputs with densities \(f\) and \(g\), the sum has density \(f*g\). 
The \emph{maximal EPI} states that its entropy is at least the larger input entropy~\cite{madiman2018entropy, gavalakis2026compact}.
Equivalently,
\begin{equation} \label{eq:maxEPI}
 0\leq D(f*g)\leq\min\{D(f),D(g)\}.
\end{equation}
Suppose, for example, that \(g\) has the higher entropy.
Then \(D(g)-D(f*g)\) is the entropy gained by adding the other input, and \(D(f*g)\) is the deficit that remains.
On connected groups, Gavalakis, Kontoyiannis, Sriramu, and Wagner~\cite[Thm.~1.4]{gavalakis2026compact} establish a lower bound on this gain in terms of the two input entropies. 
Iterating their bound controls the rate at which a random walk approaches Haar measure.
This connects the EPI to classical work on convergence of convolution powers~\cite{kawada1940probability, stromberg1960probabilities} and
on convergence in relative entropy~\cite{johnson2000entropy,harremoes2009maximum}.

In this work, we ask a complementary question: how much of the entropy deficit must remain after one convolution 
when the two input relative entropies are prescribed but both densities may vary.
Let \(\mathcal A\) be a class of pairs of square-integrable densities on \(G\). 
For any pair of input relative entropies \(d_1,d_2>0\) attainable within \(\mathcal A\), 
the sharp \emph{reverse relative entropy inequality} takes the form \(D(f*g)\geq F_{\mathcal A}(d_1,d_2)\), where
\begin{equation}
 F_{\mathcal A}(d_1,d_2)
 =\inf_{\substack{(f,g)\in\mathcal A\\
                   D(f)=d_1,\;D(g)=d_2}} D(f*g).
\end{equation}
Our aim is to identify conditions on \(\mathcal A\) under which 
this infimum is strictly positive and to determine its asymptotic behaviour 
as both input relative entropies tend to zero.

To see why the individual relative entropies alone may be insufficient 
to guarantee a positive lower bound, 
consider the densities \(f_j(x) \triangleq 1+\varepsilon\cos(2\pi jx)\), \(j=1,2\),
on the circle \(\mathbb T=\mathbb R/\mathbb Z\), where \(0<\varepsilon<1\).
Since \(f_2(x)=f_1(2x)\) and doubling preserves Haar measure under modulo one, 
we have \(D(f_1)=D(f_2)>0\).
However, their convolutions satisfy
\[
 (f_1*f_1)(x)=1+\tfrac{\varepsilon^2}{2}\cos(2\pi x),
 \qquad (f_1*f_2)(x)=1.
\]
The pairs \((f_1,f_1)\) and \((f_1,f_2)\) thus have identical input relative entropies, 
yet only the second pair gives a uniform sum. 
This difference can be understood through the Fourier representation of convolution.
Since convolution of two functions corresponds to pointwise multiplication of their Fourier coefficients~\cite{rudin1962fourier}, only frequencies present in both densities survive convolution.
This also explains the distinction between bits and angles in our opening example. 
On \(\mathbb Z_2\), the bias is the only nontrivial Fourier coefficient, 
whereas on the circle, 
two nonuniform densities may have disjoint nontrivial Fourier supports.

These observations lead to three natural questions.
How much of the entropy deficit must remain for a given degree of spectral overlap between the two input densities?
For independent copies, every active frequency is shared,
so the sum is exactly uniform only if the input is uniform~\cite{diaconis1986square}.
Nevertheless, Aldous and Diaconis~\cite[p.~96]{aldous1987strong} observed that, on growing finite groups, 
a probability distribution sampled uniformly from the probability simplex typically has a self-convolution close to uniform in total variation.
On a \emph{fixed} infinite group, can the relative entropy of a self-convolution be arbitrarily small while the input relative entropy remains fixed and positive?
On the torus \(\mathbb T^d\), can a bound on the Sobolev energy of the density prevent this phenomenon by limiting the amount of Fourier energy concentrated at high frequencies?

This spectral question is orthogonal to the one addressed by the
geometric reverse EPI of Bobkov and Madiman~\cite{bobkov2011dimensional,bobkov2012reverse}.
Inspired by Milman's reverse Brunn--Minkowski inequality~\cite{milman1986inegalite}, 
they consider independent log-concave random vectors in Euclidean space. 
After suitable volume-preserving linear transformations, they bound the entropy power of the sum from above by a universal constant times the sum of the input entropy powers. 
For i.i.d.\ log-concave inputs, related bounds hold without any transformations~\cite{cover1994maximum,madiman2018entropy}.
We seek a lower bound on the deficit left by the given convolution.
Near Haar, even a small allowance for entropy growth can exceed all the entropy left to gain. 
For example, a fixed upper bound \(A>0\) on the entropy gain for independent copies on \(G\) would give only \(D(f*f)\geq D(f)-A\), 
which is vacuous when \(D(f)\leq A\).

The entropy deficit remaining after convolution also has a direct operational interpretation in information theory.
Consider two additive channels on \(G\) in cascade, with no input constraints or intermediate processing. 
The two noises have densities \(f\) and \(g\) and are independent of each other and of the input. 
A Haar-distributed input makes the output uniform~\cite[Lemma~2]{forney2003role} and thus maximizes the output entropy. 
Since the conditional output entropy equals the noise entropy for every input distribution, a Haar-distributed input achieves capacity. 
Let \(C_1\) and \(C_2\) denote the individual channel capacities and \(C_{12}\) the end-to-end capacity.
Since the cascade adds noise of density \(f*g\), we have, in nats per channel use,
\begin{equation}
 C_1=D(f),\qquad C_2=D(g),\qquad C_{12}=D(f*g).
\end{equation}
Substituting these identities into the maximal EPI in~\eqref{eq:maxEPI} immediately yields the familiar data-processing upper bound \(C_{12}\leq\min\{C_1,C_2\}\).
On the other hand, for two binary symmetric channels, the convexity theorem of Wyner and Ziv~\cite{wyner1973theorem} yields a lower bound.
The product inequality of Land et al.~\cite{land2005bounds}, also obtained by Jog~\cite{jog2017convolution}, reads \(C_{12}\geq C_1C_2/\log 2\) in nats.
On the circle, however, the end-to-end capacity can vanish even when both component capacities are positive. 
Indeed, in our earlier example, replacing the second noise density \(f_1\) by \(f_2\) preserves both component capacities but reduces the end-to-end capacity to zero.
We are therefore led to ask how much end-to-end capacity can be guaranteed under additional constraints on the noise densities.
If the admissible pairs form a class \(\mathcal A\), the sharp lower bound is exactly \(F_{\mathcal A}(C_1,C_2)\).

\subsection{Main contributions}\label{sec: main contribution}

\begin{itemize}
\item \textbf{Reverse relative entropy inequalities via spectral overlap.}
We prove a lower bound on \(D(f*g)\) in terms of \(D(f)\), \(D(g)\),
and the \emph{normalized spectral overlap} \(\eta(f;g)\).
Our bound is positive whenever the overlap is positive. 
For i.i.d.\ inputs, we express this lower bound in terms of the \emph{Fourier participation ratio} $R(f)$ of their common density.
Furthermore, we show that if both input densities converge uniformly to the Haar density \(1\) and 
their normalized spectral overlap tends to some \(\eta_0>0\), then $D(f*g) \sim 2\eta_0 D(f)D(g)$.
However, convergence to Haar in relative entropy does not necessarily imply uniform convergence. 
To quantify the effect of this weaker mode of convergence, we determine, on connected groups, 
the sharp asymptotic coefficient \(K(a,\eta_0)\) multiplying \(D(f)D(g)\) in the lower bound as both input relative entropies tend to zero, 
subject to \(f,g\geq a\) and \(\eta(f;g)=\eta_0\), where \(a\in(0,1)\) and \(\eta_0\in(0,1/2]\) are fixed. 
In particular, we show that \(K(a,\eta_0)<2\eta_0\) for \(0<\eta_0<1/2\), with equality at the maximal overlap \(\eta_0=1/2\).

\item \textbf{Sobolev-constrained reverse inequality for i.i.d. inputs.}
For i.i.d.\ inputs with common density \(f\) on the \(d\)-dimensional torus, we establish a lower bound on the relative entropy of the self-convolution \(f*f\) in terms of the input relative entropy and the Sobolev energy of \(f\). 
In particular, under a fixed Sobolev energy bound of order \(s>0\), we show that
\[
 D(f*f)\geq c\,D(f)^{2+d/(2s)},
\]
where \(c>0\) depends only on \(d\), \(s\), and the energy bound.
We prove that the exponent is optimal for every \(s>0\). 
For \(s>d/2\), we also determine the sharp asymptotic constant as the
input relative entropy tends to zero.

\item \textbf{Impossibility of an unrestricted reverse inequality.}
For every infinite compact metrizable Abelian group and each sufficiently small \(\delta>0\), 
we construct continuous densities \(f_n\), uniformly bounded above and away from zero, 
such that
\[
 D(f_n)=\delta,\qquad D(f_n*f_n)\longrightarrow 0.
\]
Thus even for i.i.d.\ inputs, fixing the input relative entropy
at a positive value need not keep the sum away from uniformity.

\item \textbf{Capacity of cascaded additive channels.}
For two additive channels in cascade, we establish a lower
bound on the end-to-end capacity \(C_{12}\) in terms of the
individual channel capacities \(C_1\) and \(C_2\) and the
normalized spectral overlap of their noise densities.
For binary symmetric channels, we show that
\(C_{12}\sim 2C_1C_2\) as both component capacities tend to zero.
On connected groups, we determine the sharp asymptotic
coefficient multiplying \(C_1C_2\) in the same regime,
given a fixed positive spectral overlap and a common positive
lower bound on the noise densities.
On infinite groups, we show that the end-to-end capacity
can be arbitrarily small even when both component channels
are identical and their common capacity is held fixed at
a sufficiently small positive value.
\end{itemize}


\subsection*{Notation} 

Throughout this paper, $G = (G, +)$ denotes an additive compact metrizable Abelian group, and $\mu_G$ denotes its normalized Haar measure. For $1 \leq p \leq \infty$, we write $\|\cdot\|_p$ for the $L^p$-norm in $L^p(G, \mu_G)$. We use $\mathbb{T}^d = (\mathbb{R} / \mathbb{Z})^d$ for the $d$-dimensional torus, and $|k|_2$ for the Euclidean norm of $k \in \mathbb{Z}^d$. For a set $A$, let $\mathbbm{1}_A$ or $\mathbbm{1}\{A\}$ be its indicator function, and $|A|$ denotes its cardinality when $A$ is a finite set. For $N \in \mathbb{N}$, write $[N] \triangleq \{1,\ldots, N\}$. For $x \in \mathbb{R}$, write $x_+ \triangleq \max\{x, 0\}$. All logarithms are natural, with the convention $0 \log 0 = 0$. We write $f \sim g$ if $f /g  \to 1$, $f \lesssim g $ (resp. $f \gtrsim g$) if $f \leq Cg$ (resp. $f \geq Cg$) for some universal constant $C > 0$ that is independent of the asymptotic parameter. We also write $f \asymp g$ if both $f \lesssim g$ and $f \gtrsim g$.

\section{Preliminaries} \label{sec: preliminaries}

In this section, we introduce the mathematical preliminaries used throughout the paper. We first review Fourier analysis on compact Abelian groups in \cref{sec: Fourier analysis on CA group}. We then introduce the notions of spectral energy, normalized spectral overlap, Fourier participation ratio, and Sobolev energy in \cref{sec: spectral energy function}, which serve as a basis of our reverse relative entropy inequalities.

\subsection{Fourier analysis on compact Abelian group} \label{sec: Fourier analysis on CA group}

In this section, we review some useful basics from Fourier analysis on compact Abelian group. Then introduce relative entropy with respect to the Haar measure for densities on group. Interested readers may referred to \cite{rudin1962fourier}.



\begin{definition}[Dual group] \label{defn: dual group}
    Let $G$ be a compact metrizable Abelian group. Write $\widehat{G}$ as the \textit{dual group} 
    of $G$, equipped with pointwise multiplication,  where 
    \begin{align*}
        \widehat{G} = \{\chi: G \to \mathbb{T} : \chi \text{ is a continuous homomorphism}\}
    \end{align*}
    is the set of all continuous characters from $G$ to $\mathbb{T}$. We denote $\mathbf{1} \triangleq e_{\widehat{G}}$ to be the identity element of $\widehat{G}$.
\end{definition}

\begin{definition}[Fourier coefficient] \label{defn: Fourier coefficient}
    For any $f \in L^1(G,\mu_G)$
    , define its \textit{Fourier coefficient} at $\chi \in \widehat{G}$ as
    \begin{align*}
        \widehat{f}(\chi) \triangleq \int_G f(x) \overline{\chi(x)} \mu_G(dx)
    \end{align*}
\end{definition}

\begin{definition}[Convolution] \label{defn: convolution}
    For $f, g \in L^1(G, \mu_G)$, their \textit{convolution} $f * g$ is defined as 
    \begin{align*}
        (f * g)(x) \triangleq \int_G f(y) g(x-y) \mu_G(dy).
    \end{align*}
\end{definition}

Fourier analysis and convolution on compact Abelian group possess some useful properties. The convolution theorem naturally extends, i.e.,
\begin{align*}
    \widehat{(f * g)}(\chi) = \widehat{f}(\chi) \widehat{g}(\chi)
\end{align*}
for all $\chi \in \widehat{G}$. For $f \in L^2(G,\mu_G)$,\footnote{Since $\mu_G(G) = 1$ is a finite measure, $L^2(G, \mu_G) \subseteq L^1(G, \mu_G)$.} applying Plancherel's identity gives
\begin{align*}
    \|f\|_2^2 = \sum_{\chi \in \widehat{G}} |\widehat{f}(\chi)|^2.
\end{align*}
For real-valued $f \in L^1(G, \mu_G)$, we further have
\begin{align*}
    \widehat{f}(\chi^{-1}) = \overline{\widehat{f}(\chi)}.
\end{align*}
\begin{definition}[Density] \label{defn: density}
    We say that a function $f$ is a \textit{density} on $G$ with respect to $\mu_G$ if $f$ is a non-negative measurable function satisfying $\int_G f d\mu_G = 1$. In particular, the Haar probability measure correspond to the constant density $f \equiv 1$.
\end{definition}

In particular, if $X$ and $Y$ are independent $G$-valued random variables with densities $f$ and $g$, respectively, then $X+Y$ has density $f * g$.

\begin{definition}[Relative entropy] \label{defn: relative entropy}
    For a density $f$, we define its \textit{relative entropy} with respect to the normalized Haar measure as 
    \begin{align*}
        D(f) \triangleq D(f d\mu_G\| \mu_G) \triangleq \int_G f(x) \log f(x) \mu_G(dx).
    \end{align*}
\end{definition}
Unlike the usual relative entropy between two arbitrary probability measures, the relative entropy considered in this paper is taken with respect to the normalized Haar measure $\mu_G$.
By non-negativity of relative entropy, $D(f) \geq 0$, with equality if and only if $f = 1$ almost everywhere. Intuitively, $D(f)$ quantifies the deviation of $f$ from the Haar measure. 

When $G$ is connected, every non-trivial character $\mathbf{1} \neq \chi \in \widehat{G}$ is a surjection on $\mathbb{T}$, hence the pushforward of $\mu_G$ under $\chi$ is the normalized Haar measure on $\mathbb{T}$. A particular group of interest in this paper is the $d$-dimensional torus $\mathbb{T}^d \cong (\mathbb{R} / \mathbb{Z})^d$, equipped with the standard operation on $\mathbb{T}^d$, whose dual group can be identified as $\mathbb{Z}^d$. In this case, the Fourier coefficients are written as
\begin{align*}
    \widehat{f}(k) = \int_{\mathbb{T}^d} f(x) e^{-2\pi i \langle k,x\rangle} \mu_{\mathbb{T}^d}(dx),
\end{align*}
for all $k \in \mathbb{Z}^d$, where $\langle \cdot, \cdot \rangle$ denotes the standard inner product 

\subsection{Spectral energy, overlap, and Fourier participation ratio} \label{sec: spectral energy function}
We now introduce several spectral quantities that characterize the distribution of the Fourier energy and its retention under convolution. These quantities play a central role in our reverse relative entropy inequalities.

\begin{definition}[Spectral energy] \label{defn: spectral energy}
    For density $f \in L^2(G,\mu_G)$, define its \textit{spectral energy} as  
    \begin{align*}
        \mathsf{S}(f) \triangleq \|f-1\|_2^2.
    \end{align*}
\end{definition}
\begin{definition}[Mutual spectral energy] \label{defn: mutual spectral energy}
    For densities $f, g \in L^2(G, \mu_G)$, define the \textit{mutual spectral energy} between $f$ and $g$ as 
    \begin{align*}
        \mathsf{S}(f; g) \triangleq \|f * g -1\|_2^2.
    \end{align*}
\end{definition}
It is clear that $\mathsf{S}(f; g) = \mathsf{S}(f * g)$. Further, note that $\widehat{f}(\mathbf{1}) = 1$, applying Plancherel's theorem and convolution theorem gives
\begin{align*}
     \mathsf{S}(f) = \sum_{\chi \neq \mathbf{1}} |\widehat{f}(\chi)|^2, \qquad \mathsf{S}(f; g) = \sum_{\chi \neq \mathbf{1}} |\widehat{f}(\chi)|^2 |\widehat{g}(\chi)|^2.
\end{align*}

\begin{definition}[Normalized spectral overlap] \label{defn: spectral overlap}
    For two non-Haar densities $1 \neq f, g \in L^2(G,\mu_G)$, define the \emph{normalized spectral overlap between} $f$ and $g$ as
    \begin{align}
        \eta(f; g) \triangleq \frac{\mathsf{S}(f; g)}{\mathsf{S}(f) \mathsf{S}(g)}. \label{eq: normalized spectral overlap}
    \end{align}
\end{definition}

Equivalently, we can write
\begin{align}
    \eta(f; g) = \frac{\sum_{\chi \neq \mathbf{1}} |\widehat{f}(\chi)|^2 |\widehat{g}(\chi)|^2}{\sum_{\chi \neq \mathbf{1}} |\widehat{f}(\chi)|^2\sum_{\chi \neq \mathbf{1}} |\widehat{g}(\chi)|^2} \in [0,1] \label{eq: spectral overlap in unit interval}
\end{align}
by Cauchy-Schwarz inequality. The normalized spectral overlap quantifies the common non-trivial Fourier energies that $f$ and $g$ occupy. In particular, $\eta(f;g) = 0$ if and only if their non-trivial Fourier supports are disjoint, equivalently, $f * g = 1$ almost everywhere.

\begin{definition}[Fourier participation ratio] \label{defn: Fourier participation ratio}
    For a non-Haar density $1 \neq f \in L^2(G, \mu_G)$, we define its \textit{Fourier participation ratio} as 
    \begin{align}
        R(f) \triangleq \frac{(\mathsf{S}(f))^2}{\mathsf{S}(f;f)} = \frac{1}{\eta(f;f)}. \label{eq: Fourier participation ratio}
    \end{align}
\end{definition}

This quantity is closely related to the \textit{inverse participation ratio} considered in \cite{Aulbach2004PhaseSpace} for quantifying how the spectral energy of a density is distributed across its Fourier modes. In our paper, the Fourier participation ratio can be understood as a measure of the effective number of non-trivial Fourier modes that carry the spectral energy of $f$. In particular, we always have $R(f) \geq 1$, and $R(f) = m$ when the spectral energy is equally distributed among $m$ non-trivial Fourier modes.


For densities on the $d$-dimensional torus, we introduce the following weighted spectral quantity.
\begin{definition}[Sobolev energy] \label{defn: Sobolev energy}
    Let $\mathbb{T}^d$ be the $d$-dimensional torus. For density $f \in L^2(\mathbb{T}^d, \mu_{\mathbb{T}^d})$ and $s > 0$, define its \textit{Sobolev energy} at $s$ as,\footnote{The parameter $s$ is usually referred to the \emph{Sobolev regularity order} in the literature.}
    \begin{align*}
        \mathsf{E}_s(f) \triangleq \sum_{k \in \mathbb{Z}^d \setminus \{0\}} |k|_2^{2s} |\widehat{f}(k)|^2,
    \end{align*}
    where $|k|_2$ denotes the Euclidean norm of $k \in \mathbb{Z}^d$.
\end{definition}

The Sobolev energy $\mathsf{E}_s(f)$ assigns greater weight to high frequency components, where the parameter $s$ determines the strength of this penalization and hence the degree of regularity imposed, thereby providing more quantitative control over the spectrum of $f$.

To relate the above quantities, we introduce the auxiliary function $\Phi: \mathbb{R}_{\geq 0} \to \mathbb{R}_{\geq 0}$ defined by 
\begin{align*}
    \Phi(t) = t \log t -t  + 1.
\end{align*}
In particular, for any density $f$, we have 
\begin{align*}
    D(f) = \int_G \Phi(f) d\mu_G.
\end{align*}
We further define the auxiliary function $r: \mathbb{R}_{\geq 0} \to \mathbb{R}_{\geq 0}$ by
\begin{align*}
    r(t) \triangleq \begin{cases}
        \frac{\Phi(t)}{(t-1)^2}, & t \neq 1, \\
        \frac{1}{2}, & t = 1.
    \end{cases}
\end{align*}
The function $r$ is continuous and strictly decreasing. These auxiliary functions allow us to establish the following comparison lemma between relative entropy and spectral energy, where the proof is provided in \cref{app: proof of comparison lemma}. 


\begin{lemma}[Results from \cite{sason2016divergence}] \label{lemma: comparison between relative entropy and spectral energy}
    Let $f \in L^2(G, \mu_G)$ be a density. Then the following statements hold:
    \begin{enumerate}
        \item [(i)] $\mathsf{S}(f) \geq e^{D(f)} - 1$.
        \item [(ii)] If $f \in [a,b]$ a.e. for some $0 \leq a < 1$ and $b > 1$, then,
        \begin{align*}
            r(b) \mathsf{S}(f) \leq D(f) \leq r(a) \mathsf{S}(f).
        \end{align*}
        \item [(iii)] For a sequence of non-Haar densities $\{f_n\}_{n \in \mathbb{N}}$ satisfying $\|f_n - 1\|_\infty \to 0$, we have
        \begin{align*}
            D(f_n) \sim \frac{1}{2}\mathsf{S}(f_n).
        \end{align*}
    \end{enumerate}
\end{lemma}

\section{Main results} \label{sec: main results}

In this section, we present our main results on reverse relative entropy inequalities (RREI) on compact Abelian groups. Recall that~\cite[Equation (8)]{gavalakis2026compact}, for any two densities $f, g$ on $G$, the (forward) relative entropy inequality holds by Jensen's inequality and translation invariance of the Haar measure, i.e.,
\begin{align*}
    D(f * g) \leq \min\{D(f), D(g)\}.
\end{align*}
In contrast, we are interested in establishing lower bounds on $D(f * g)$ in terms of the individual relative entropies $D(f)$ and $D(g)$, and some additional spectral structures determined by $f, g$. Later, we also show that strictly positive entropy-only lower bounds cannot be obtained on infinite compact Abelian groups without additional restrictions on the underlying densities.

In \cref{sec: RREI via spectral overlap}, we establish overlap-based RREIs and characterize their sharp asymptotic behaviour in the vanishing relative entropy regime. \cref{sec: RREI via Sobolev} develops Sobolev-constrained RREIs with optimal exponents and sharp asymptotic constants under sufficient regularity. Finally, we show that unrestricted reverse relative entropy inequality is impossible on infinite compact Abelian groups in \cref{sec: impossiblity}.

\subsection{Sharp reverse relative entropy inequalities via spectral overlap} \label{sec: RREI via spectral overlap}

We first establish an RREI in terms of the normalized spectral overlap defined as in \cref{defn: spectral overlap}, then subsequently characterize its sharp asymptotic behaviour in the vanishing relative entropy regime.

\begin{theorem} \label{thm: spectral RREI}
    Let $G$ be a compact metrizable Abelian group, and let $f, g \in L^2(G, \mu_G)$ be some non-Haar densities. Then
    \begin{align}
        D(f * g) \geq \Phi(1 + \sqrt{\mathsf{S}(f) \mathsf{S}(g)})  \eta(f; g)\geq \Phi\left(1 + \sqrt{(e^{D(f)}-1)(e^{D(g)} - 1)} \right) \eta(f; g). \label{eq: spectral RREI}
    \end{align}
\end{theorem}

\begin{proof}
    See \cref{app: proof of spectral RREI}.
\end{proof}

This theorem provides a lower bound on the relative entropy of $f*g$ in terms of the individual relative entropies of $f$ and $g$, respectively, and their normalized spectral overlap $\eta(f;g)$. Whenever $\eta(f;g) > 0$, the lower bound in \eqref{eq: spectral RREI} are strictly positive. Since the Fourier transform of convolution of two densities corresponds to pointwise multiplication in the Fourier domain, the spectrum overlap is essential in determining the relative entropy retained after convolution. Therefore, the normalized spectral overlap captures this additional structure and enables a non-trivial RREI. An immediate consequence of \cref{thm: spectral RREI} is a lower bound for two identical densities, for which the normalized spectral overlap can be replaced by the reciprocal of the Fourier participation ratio.

\begin{corollary}\label{cor: identical input spectral RREI}
    Let $f \in L^2(G, \mu_G)$ be some non-Haar density. Then
    \begin{align*}
        D(f * f) \geq \frac{(D(f) - 1)e^{D(f)} + 1}{R(f)}.
    \end{align*}
\end{corollary}

\begin{proof}
    See \cref{app: proof of spectral RREI}.
\end{proof}


We are particularly interested in the asymptotic regime when the densities is close to the Haar measure, i.e., the relative entropies are close to 0. Inspired by \cref{lemma: comparison between relative entropy and spectral energy}, when a sequence of densities $\{f_n\}_n$ converge uniformly to Haar, i.e., $\|f_n-1\|_\infty \to 0$, their relative entropies converge asymptotically to half of their spectral energies. This suggests a product-type asymptotic relation between the relative entropy of the convolution of two densities and their individual relative entropies.

\begin{theorem} \label{thm: product asymptotics of near-Haar densities}
    Let $\{f_n\}_{n\in \mathbb{N}}$ and $\{g_n\}_{n \in \mathbb{N}}$ be sequences of non-Haar densities on $G$ that converge uniformly to the Haar measure, i.e., 
    \begin{align*}
        \|f_n - 1\|_\infty \to 0, \qquad \|g_n - 1\|_\infty \to 0.
    \end{align*}
    Then
    \begin{align*}
        \frac{D(f_n * g_n)}{D(f_n)D(g_n)} = \eta(f_n; g_n) (2 + o(1)).
    \end{align*}
    In particular, if $\eta(f_n; g_n) \to \eta_0$ for some $\eta_0 > 0$, then 
    \begin{align}
        D(f_n * g_n) \sim 2\eta _0 D(f_n) D(g_n). \label{eq: product asymptotic for fixed overlap}
    \end{align}
\end{theorem}

\begin{proof}
    See \cref{app: proof of prodcut asymptotics}.
\end{proof}

This identifies the exact leading-order between the relative entropy of the convolution and the product of the individual entropies in the uniformly near-Haar regime. 
However, convergence in relative entropy is a weaker mode of convergence than uniform convergence to Haar.\footnote{For example, consider the sequence of densities \(f_n(x)=1+\mathbf{1}_{[0,1/n)}(x)-1/n\) on \(\mathbb T\), where \(n\geq 2\). Since \(\log t\leq t-1\) for \(t>0\), we have \(D(f_n)\leq \mathsf{S}(f_n)=(n-1)/n^2\to 0\), whereas \(\|f_n-1\|_\infty=1-1/n\to 1\).} Consequently, the coefficient $2\eta_0$ in \eqref{eq: product asymptotic for fixed overlap} need not be asymptotically optimal for the class of densities whose relative entropies are vanishing. This motivates the following extremal problem: for fixed individual relative entropies and normalized spectral overlap, what is the smallest possible relative entropy of their convolution. In light of this, let $G$ be a non-trivial connected compact metrizable Abelian group, and fix $a \in (0,1)$ and $\eta_0 \in (0,1/2]$,\footnote{Since \(G\) is connected, 
its dual \(\widehat G\) is torsion-free \cite[Cor.~1 to Thm.~31, p.~100]{morris1977pontryagin}.
Thus every nontrivial character \(\chi\) is distinct from \(\bar\chi=\chi^{-1}\). 
Since \(f\) is real-valued, \(\widehat f(\bar\chi)=\overline{\widehat f(\chi)}\), 
so \(2|\widehat f(\chi)|^2\leq \mathsf S(f)\) for every \(\chi\neq 1\).
Consequently, \(\eta(f;g)\leq 1/2\).} define for $d_1, d_2 > 0$,
\begin{align}
    \mathcal E_{a, \eta_0} (d_1, d_2) \triangleq \{ & (f,g) \in L^2(G,\mu_G) \times L^2(G, \mu_G) : \nonumber \\
    & a \leq f,g \text{ are densities} , D(f) = d_1, D(g) = d_2, \eta(f;g) = \eta_0\} \label{eq: collection of densities with prescribed parameters}
\end{align}
to be the collection of pairs of densities in $G$ that have prescribed individual relative entropies $(D(f), D(g)) = (d_1, d_2)$ and normalized spectral overlap $\eta(f; g) = \eta_0$. The following theorem strengthens \cref{thm: spectral RREI} in the vanishing relative entropy regime by identifying the optimal asymptotic multiplicative constant.

\begin{theorem} \label{thm: sharp asymptotic RREI under fixed spectral overlap}
    Let $G$ be a non-trivial connected compact metrizable Abelian group. Let $a \in (0,1)$, $\eta_0 \in (0,1/2]$, and let $\mathcal E_{a,\eta_0}(d_1, d_2)$ be defined as in \eqref{eq: collection of densities with prescribed parameters}. Then
    \begin{align}
        \lim_{d_1,d_2\downarrow 0} \inf_{(f,g) \in \mathcal E_{a,\eta_0}(d_1,d_2)} \frac{D(f*g)}{d_1d_2} = K(a, \eta_0), \quad K(a, \eta_0) \triangleq \frac{\eta_0}{2}\left(r(a) - \sqrt{2\eta_0} \left(r(a)-\tfrac{1}{2}\right) \right)^{-2}. \label{eq: sharp asymptotic spectral RREI}
    \end{align}
\end{theorem}

\begin{proof}
    See \cref{app: proof of sharp asymptotic RREI}.
\end{proof}

In particular, $K(a, \eta_0) < 2\eta_0$ for every $\eta_0 \in (0,1/2)$, while $K(a, 1/2) = 1$. 
Therefore, \cref{thm: sharp asymptotic RREI under fixed spectral overlap} provides a finer characterization of the asymptotic behaviour in the vanishing relative entropy regime, beyond that obtained under uniform convergence to Haar in \cref{thm: product asymptotics of near-Haar densities}.


\subsection{Sobolev-constrained reverse relative entropy inequality} \label{sec: RREI via Sobolev}
The preceding results established RREI in terms of the normalized spectral overlap and Fourier participation ratio of the densities, one may ask whether similar reverse inequalities can be obtained under more conventional regularity assumptions on the underlying densities. In the following, we focus on the $d$-dimensional torus $\mathbb{T}^d$, and consider the Sobolev energy as defined in \cref{defn: Sobolev energy}.

One of the advantage of the Sobolev energy is that it can be computed or estimated directly from the weak derivatives 
of the densities, without explicitly computing its Fourier coefficients \cite{borthwick2020spectral}. For instance, for positive integer $m$, we can compute 
\begin{align*}
    E_m(f) = \frac{1}{(2\pi)^{2m}}\int_{\mathbb{T}^d} \sum_{i_1,\ldots, i_m=1}^d \left| \frac{\partial^m f}{\partial x_{i_1}\cdots\partial x_{i_m}}(x)\right|^2\mu_{\mathbb{T}^d}(dx),
\end{align*}
whenever the corresponding weak derivatives are in $L^2(\mathbb{T}^d, \mu_{\mathbb{T}^d})$. For non-integer $0 < s < m$, we can approximate the Sobolev energy by 
\begin{align*}
    E_s(f) \leq \mathsf{S}(f)^{1-s/m} E_m(f)^{s/m}.
\end{align*}

Recall that the Fourier participation ratio measures the dispersion of the Fourier energy of the density, which does not depends on the locations of the active frequencies. In contrast, the Sobolev energy assigns greater weights to higher frequencies. Therefore, it acts as a control on the spectral distribution by penalizing high frequency components. In the following theorem, we establish an RREI for identical input densities, characterized by Sobolev energy.

\begin{theorem}\label{thm: Sobolev RREI}
    Consider the $d$-dimensional torus $\mathbb{T}^d$, let $s > 0$, and let $f \in L^2(\mathbb{T}^d, \mu_{\mathbb{T}^d})$ be a non-Haar density with $E_s(f) < \infty$. Denote $\alpha = d / 2s$. Then
    \begin{align}
        D(f * f) \geq \frac{\kappa_{d,s}}{2} \cdot \frac{D(f)^{2+\alpha}}{(E_s(f))^\alpha}, \qquad \kappa_{d,s} \triangleq \frac{2(\alpha+1)\alpha^\alpha}{3^d(\alpha+2)^{\alpha + 1}}. \label{eq: Sobolev RREI} 
    \end{align}
    Moreover, the exponent $2+\alpha$ in \eqref{eq: Sobolev RREI} is optimal in the sense that, for any $\alpha' < 2 + \alpha$ and any $c_L > 0$, the inequality
    \begin{align*}
        D(f * f) \geq c_L(D(f))^{\alpha'}
    \end{align*}
    cannot hold uniformly over all non-Haar densities satisfying $E_s(f) \leq L^2$ for any fixed Sobolev energy budget $L > 0$.
\end{theorem}
\begin{proof}
    See \cref{app: proof of Sobolev RREI}.
\end{proof}

As stated in \cref{thm: Sobolev RREI}, we established an optimal exponent for every $s > 0$. However, the multiplicative constant in \eqref{eq: Sobolev RREI} is not necessarily optimal. Under a stronger regularity assumption, the exact leading constant can also be characterized. 

\begin{corollary} \label{cor: sharp asymptotic Sobolev RREI}
   Let $s > d/2$ and $L > 0$. For $\delta>0$, define
   \begin{align*}
       \mathcal H_{d,s,L}(\delta) \triangleq \{f \in L^2(\mathbb{T}^d, \mu_{\mathbb{T}^d}): f \text{ is a density}, D(f) = \delta, E_s(f) \leq L^2\}.
   \end{align*}
   Then
   \begin{align}
       \lim_{\delta \downarrow 0} \inf_{f \in \mathcal H_{d,s,L}(\delta)} \frac{D(f * f)}{(D(f))^{2+\alpha}} = \frac{2^{1+\alpha} c_{d,s}}{L^{2\alpha}}, \qquad c_{d,s} \triangleq \frac{2(\alpha+1)\alpha^\alpha}{v_d (\alpha+2)^{\alpha+1}}, \label{eq: sharp Sobolev}
   \end{align}
   where $v_d = \pi^{d/2}/\Gamma(d/2+1)$ denotes the volume of the Euclidean unit ball in $\mathbb{R}^d$.
\end{corollary}

\begin{proof}
    See \cref{app: proof of sharp Sobolev}.
\end{proof}

Under a fixed Sobolev energy budget $E_s(f) \leq L^2$, the regularity assumptions $s > d/2$ is crucial in the sense that it ensures that convergence in relative entropy implies uniform convergence to Haar. Consequently, the asymptotic equivalence between relative entropy and spectral energy holds uniformly over the admissible class $\mathcal H_{d,s,L} (\delta)$ as $\delta \downarrow 0$. The restriction $s > d/2$ is only required for establishing the matching lower bound. The construction for the upper bound, as demonstrated in \cref{app: proof of sharp Sobolev}, that attains the coefficient in \eqref{eq: sharp Sobolev} holds for every $s > 0$.


\subsection{Impossibility of unrestricted reverse relative entropy inequalities} \label{sec: impossiblity} 
Therefore, RREIs can be established under various spectral constraints, a natural question is whether such restrictions are necessary for obtaining non-trivial lower bounds. In particular, one may seek for an inequality of the form
\begin{align*}
    D(f * g) \geq F(D(f), D(g)),
\end{align*}
for some function $F$ with $F(d_1, d_2) > 0$ whenever $d_1, d_2 > 0$, where the relative entropy of the convolution can be lower bounded solely in terms of the individual relative entropies, without additional assumptions on the underlying densities. The following theorem demonstrates the impossibility of such an unrestricted RREI on infinite groups, even in the case of identical inputs.

\begin{theorem} \label{thm: impossiblity of unrestricted RREI}
    Let $G$ be an infinite compact metrizable Abelian group. For every $\delta \in (0, (3/4) \log 3 - \log 2)$ and every integer $n \geq 1$, there exists a density $f_n$ on $G$ such that $D(f_n) = \delta$ and 
    \begin{align*}
        D(f_n * f_n) \leq \Phi(3/4) \frac{3n-2}{n^2} = O(n^{-1}).
    \end{align*}
    Consequently, there is no RREI of the form $D(f * f) \geq F(D(f))$ with $F(\delta) > 0$ whenever $\delta > 0$.
\end{theorem}
\begin{proof}
    See \cref{app: proof of impossiblity}.
\end{proof}

\begin{remark} \label{remark: general}
    The construction in the proof of \cref{thm: impossiblity of unrestricted RREI} can be generalized to show that, even within the class of continuous densities uniformly bounded away from zero and infinity, an unrestricted RREI is still impossible. The details are discussed in \cref{app: proof of impossiblity}.
\end{remark}

\cref{thm: impossiblity of unrestricted RREI} complements our positive results in \cref{thm: spectral RREI} and \cref{thm: Sobolev RREI} by emphasizing the necessity of quantitative spectral control. In particular, our constructions in the proofs also demonstrate that neither continuity nor uniform pointwise bounds on the densities are sufficient to guarantee a non-trivial RREI. These observations motivate the quantitative spectral constraints considered in this paper.

\section{Application to cascaded additive channels} \label{sec: application to cascaded additive channels}

In this section, we extend our discussion of our RREIs to their operational implications. Recall that the density of the sum of two independent random variables can be described by the convolution of their densities. Therefore, we investigate its application on establishing lower bounds on the capacity of a cascaded additive channel in terms of the capacities of its individual component channels.

\begin{figure}[!htbp]
    \tikzstyle{box}=[rectangle, draw, text centered, circle]
    \tikzstyle{line} = [draw, -latex']
    \centering
    \begin{tikzpicture}[scale=1, every node/.style={scale=1}]
        \draw [->, thick] (0, 0) -- (2, 0); \node at (1, 0.5) {$X$};
        \draw [thick] (2.5, 0.0) circle [radius = 0.5]; \node at (2.5, 0.0) {$+$};
        \draw [->, thick] (3, 0) -- (5,0); \node at (4, 0.5) {$Y$};
        \draw [thick] (5.5, 0.0) circle [radius = 0.5]; \node at (5.5, 0.0) {$+$};
        \draw [->, thick] (6,0) -- (8,0); \node at (7, 0.5) {$W$};
        \draw [->, thick] (2.5, 1.5) -- (2.5, 0.5); \node at (2.5, 1.8) {$Z_f$};
        \draw [->, thick] (5.5, 1.5) -- (5.5, 0.5); \node at (5.5, 1.8) {$Z_g$};
    \end{tikzpicture}
    \caption{Cascaded additive channel}
    \label{fig: cascaded additive channel}
\end{figure}
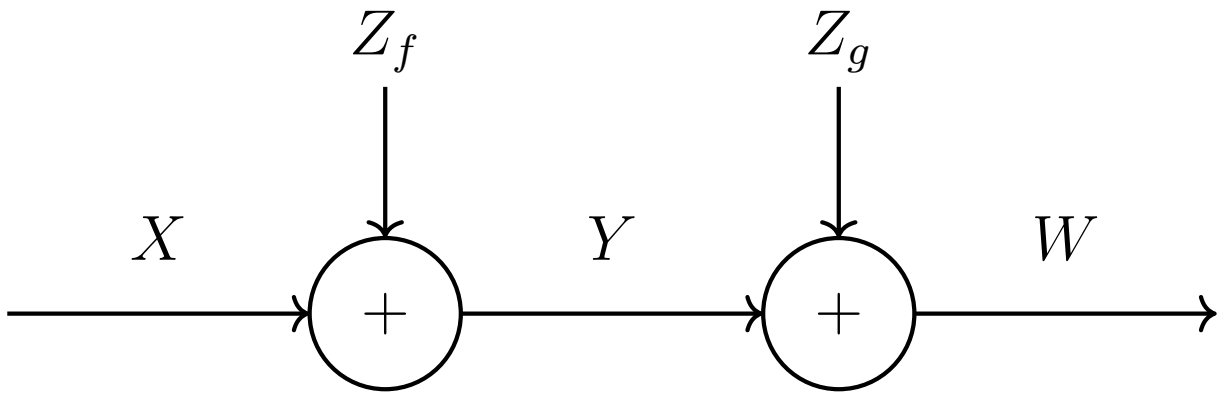

Let $G$ be a compact metrizable Abelian group, and let $f, g \in L^2(G, \mu_G)$ be some densities and let $Z_f \sim f$, $Z_g \sim g$ be independent. Consider two additive channels with noise $Z_f$ and $Z_g$, respectively. Then the cascaded additive channel with intermediate state $Y$ and output $W$ can be described by
\begin{align}
    Y \triangleq X + Z_f, \qquad W \triangleq Y + Z_g, \label{eq: description of cascaded additive channel}
\end{align}
where $Z_f$ and $Z_g$ are independent of the input $X$. A figure of the cascaded additive channel is depicted in \cref{fig: cascaded additive channel}.

We assume there are no input constraints and no intermediate processing between the two channels. In the following, we denote the capacities of the first and second channels by $C_1$ and $C_2$, respectively, and the capacity of the cascaded channel by $C_{12}$. All capacities are measured in nats/channel use.

For an additive channel with noise density $f$, the mutual information between the input and output satisfies
\begin{align*}
    I(X ; X + Z_f) = D(f) - D(\mathrm{Law}(X) * f) \leq D(f)
\end{align*}
by non-negativity of relative entropy. Equality is attained when $\mathrm{Law}(X) = \mu_G$, since the corresponding output is distributed according to the Haar measure.  Since the cascaded channel is an additive channel with noise $Z_f + Z_g$, hence with noise density $f * g$, we have
\begin{align}
    C_1 = D(f), \qquad C_2 = D(g), \qquad C_{12} = D(f * g).\label{eq: capacity in terms of relative entropy}
\end{align}

Upper and lower bounds on the capacity of cascaded additive channel are extensively studied. By data-processing inequality, the capacity of the cascaded channel satisfies $C_{12} \leq \min\{C_1, C_2\}$. This provides an upper bound on the capacity retained after cascading two additive channels. It is natural to ask whether a corresponding lower bound can be established in terms of the individual channel capacities.

For a finite Abelian group $G$ with group order $|G|<\infty$, the subadditivity of Shannon entropy gives
\begin{align*}
    H(Z_f + Z_g) \leq H(Z_f, Z_g) \leq H(Z_f) + H(Z_g).
\end{align*}
Combining with \eqref{eq: capacity in terms of relative entropy}, we have
\begin{align}
    C_{12} = \log |G| - H(Z_f + Z_g) \geq C_1 + C_2 - \log |G|. \label{eq: trivial capacity lower bound}
\end{align}
However, capacity is always non-negative. Hence, the lower bound in \eqref{eq: trivial capacity lower bound} is not informative in the small sum-capacity regime, i.e., whenever $C_1 + C_2 \leq \log |G|$.

Another lower bound in terms of the individual channel capacities has been studied in \cite{jog2017convolution} using a convolution inequality on the binary group $\mathbb{Z}_2$. In particular, on cascaded binary symmetric channels (BSCs), we have
\begin{align}
    C_{12} \geq \frac{C_1C_2}{\log 2}. \label{eq: BSC capacity lower bound}
\end{align}
This lower bound remains positive whenever both individual channel capacities are positive.

The lower bound in \cref{eq: trivial capacity lower bound} is not meaningful for infinite compact Abelian groups, whereas the positive product lower bound in \cref{eq: BSC capacity lower bound} cannot be extended to such groups generally. By \cref{thm: impossiblity of unrestricted RREI}, the capacity of the cascaded channel can be arbitrarily small even when both individual channels' capacities are fixed at the same sufficiently small positive value. Hence, individual channel capacities alone are insufficient to guarantee a positive amount of capacity retention. Incorporating the normalized spectral overlap between the noise densities, we have the following lower bound and its sharp asymptotic characterization in the vanishing capacity regime.

\begin{corollary}
    Let $G$ be a compact metrizable Abelian group, and consider a cascaded additive channel as described in \eqref{eq: description of cascaded additive channel}. Then for non-Haar densities $f, g$,
    \begin{align}
        C_{12} \geq \eta(f;g) \Phi\left(1 + \sqrt{(e^{C_1} - 1) (e^{C_2} - 1)}\right). \label{eq: capacity lower bound}
    \end{align}
    Further suppose $G$ is non-trivial and connected, for fixed $a \in (0,1)$ and $\eta_0 \in (0,1/2]$, then
    \begin{align}
        \lim_{C_1, C_2\downarrow 0} \inf_{(f,g) \in \mathcal E_{a, \eta_0}(C_1, C_2)} \frac{C_{12}}{C_1C_2} = K(a, \eta_0), \label{eq: capacity asymptotic}
    \end{align}
    where $\mathcal E_{a,\eta_0}$ and $K(a, \eta_0)$ are defined as in \eqref{eq: collection of densities with prescribed parameters} and \eqref{eq: sharp asymptotic spectral RREI}.
\end{corollary}
\begin{proof}
    Recall from \eqref{eq: capacity in terms of relative entropy} that the capacity can be expressed in terms of the relative entropy of the noise. Combining with \cref{thm: spectral RREI} gives the lower bound in \eqref{eq: capacity lower bound}, and combining with \cref{thm: sharp asymptotic RREI under fixed spectral overlap} gives the sharp asymptotic characterization in \eqref{eq: capacity asymptotic}.
\end{proof}


Our other results also extend to the capacity of cascaded additive channel on some specific groups. On the binary group $\mathbb{Z}_2$, there is only one non-trivial character $\chi' \neq \mathbf{1}$, so 
\begin{align*}
    \eta(f;g) = \frac{\sum_{\chi \neq \mathbf{1}} |\widehat{f}(\chi)|^2 |\widehat{g}(\chi)|^2}{\sum_{\chi \neq \mathbf{1}} |\widehat{f}(\chi)|^2\sum_{\chi \neq \mathbf{1}} |\widehat{g}(\chi)|^2} = \frac{|\widehat{f}(\chi')|^2 |\widehat{g}(\chi')|^2}{|\widehat{f}(\chi')|^2 |\widehat{g}(\chi')|^2} = 1.
\end{align*}
for all non-Haar densities $f, g$. Also, convergence in relative entropy implies uniform convergence to Haar on finite groups, \cref{thm: product asymptotics of near-Haar densities} implies\footnote{This does not contradict to the lower bound \eqref{eq: BSC capacity lower bound}, since their bound holds for any $C_1, C_2 > 0$, while this is an asymptotic characterization.}
\begin{align*}
    C_{12} \sim 2 C_1 C_2, \qquad C_1, C_2 \downarrow 0.
\end{align*}
For cascaded additive channels on the $d$-dimensional torus $\mathbb{T}^d$ with identical, independent noise densities $f$, \cref{thm: Sobolev RREI} also yields
\begin{align*}
    C_{12} \geq \frac{\kappa_{d,s}}{2} \cdot \frac{C_1^{2+\alpha}}{(E_s(f))^\alpha},
\end{align*}
for non-Haar density $f$ with finite $E_s(f)$, $C_1 = D(f) = C_2$, where $\kappa_{d,s}$ is defined as in \eqref{eq: Sobolev RREI}. Again, the exponent $2 + \alpha$ is optimal under a fixed Sobolev energy budget, and the corresponding asymptotic characterization is sharp when $s > d/2$, as stated in \cref{cor: sharp asymptotic Sobolev RREI}.

\section{Conclusion and future research direction} \label{sec: conclusion}

In this work, we established various reverse relative entropy inequalities on compact Abelian groups under some spectral structural assumptions on the densities. In particular, we derived lower bounds in terms of the normalized spectral overlap and characterized sharp asymptotic behaviour in the vanishing relative entropy regime. For identical input densities on the torus, we further established Sobolev-type reverse inequalities with an optimal exponent, and identified the sharp asymptotic characterization under some regularity conditions. Besides, we also established complementary impossibility result, demonstrating additional quantitative restrictions are necessary for obtaining non-trivial reverse inequalities on general compact Abelian groups. Finally, we demonstrate the operational implications of these results through lower bounds on the capacity of cascaded additive channels.

Several research directions remain open. A natural extension of our asymptotic results is to allow the normalized spectral overlap to vary with the individual relative entropies. Another interesting question is to characterize the sharp asymptotic constant under Sobolev regularity of order $0 < s \leq d/2$, where convergence in relative entropy does not imply uniform convergence to Haar. Beyond questions within this framework, extending the spectral framework to more general constraints, and investigation on non-Abelian compact groups might also be of considerable interest.

\section*{AI Statement}
ChatGPT Astra 6.1 and 6.2 were used by the authors to explore the research topic and develop the key mathematical arguments presented in the manuscript. 
All text in this paper was written by the authors. 
The authors verified all claims in this paper and take full responsibility for the originality and validity of its contents.

\section*{Acknowledgement}
The authors thank Lampros Gavalakis for helpful discussions.
The second author gratefully acknowledges the support of the Lady Davis Fellowship.

\appendix
\crefalias{section}{appendix}

\section[]{Proof of \cref{lemma: comparison between relative entropy and spectral energy}} \label{app: proof of comparison lemma}

In this section, we prove the comparison lemma (\cref{lemma: comparison between relative entropy and spectral energy}), which provide useful relationships between the relative entropy and the spectral energy of densities. 
\begin{enumerate}
    \item [(i)] Let $f \in L^2(G, \mu_G)$ be a density. Recall that $\mathsf{S}(f) = \|f-1\|_2^2 = \|f\|_2^2 - 1$, by Jensen's inequality
    \begin{align*}
        D(f) = \int_G f\log f d\mu_G \leq \log \left(\int_G f^2 d\mu_G\right) = \log (1 + \mathsf{S}(f)).
    \end{align*}
    Rearranging yields $\mathsf{S}(f) \geq e^{D(f)} - 1$.

    \item [(ii)] Let $f \in L^2(G, \mu_G)$ be a density such that $f \in [a,b]$ a.e. for some $0 \leq a < 1$ and $b > 1$. Note that we can write
    \begin{align*}
        D(f) = \int_G \Phi(f) d\mu_G = \int_G r(f) (f-1)^2 d\mu_G.
    \end{align*} 
    Since $r$ is strictly decreasing, we have the pointwise inequality $r(b) \leq r(f(x)) \leq r(a)$ a.e. Combining $\mathsf{S}(f) = \int_G (f-1)^2 d\mu_G$ with the pointwise inequality yields
    \begin{align}
        r(b)\mathsf{S}(f) \leq D(f) \leq r(a) \mathsf{S}(f). \label{eq: comparison lemma item 2}
    \end{align}
    
    \item [(iii)] Let $\{f_n\}_{n \in \mathbb{N}}$ be a sequence of non-Haar densities such that $\|f_n - 1\|_\infty \to 0$. If $\|f_n - 1\|_\infty \leq \varepsilon$, then from \eqref{eq: comparison lemma item 2}, we have
    \begin{align*}
        r(1 + \varepsilon) \mathsf{S}(f_n) \leq D(f_n) \leq r(1- \varepsilon)\mathsf{S}(f_n), 
    \end{align*}
    and hence $r(1+\varepsilon) \leq D(f_n) / \mathsf{S}(f_n) \leq r(1 - \varepsilon)$. Letting $\varepsilon \downarrow 0$ and by continuity of $r(\cdot)$ at 1, $D(f_n) / \mathsf{S}(f_n) \to r(1) = 1/2$, or $D(f_n) \sim \frac{1}{2}\mathsf{S}(f_n)$.
\end{enumerate}

\section[]{Proof of \cref{thm: spectral RREI} and \cref{cor: identical input spectral RREI}} \label{app: proof of spectral RREI}
We first prove \cref{thm: spectral RREI}. Let $f, g \in L^2(G, \mu_G)$ be some non-Haar densities, and denote $u \triangleq f-1$, $v \triangleq g - 1$. It is clear that $\int_G u d\mu_G = 0$, and hence $u * 1 = 0$. Similarly, $1 * v = 0$, which gives
\begin{align*}
    f * g = (1 + u) * (1 + v) = 1 * 1 + \underbrace{u * 1}_{=0} + \underbrace{1 * v}_{=0} + u * v = 1 + u * v.
\end{align*}
By Cauchy-Schwarz inequality, we also have 
\begin{align*}
    |(u * v)(x)| \leq \|u\|_2 \|v\|_2 = \|f-1\|_2 \|g-1\|_2 = \sqrt{\mathsf{S}(f)\mathsf{S}(g)}.
\end{align*}
Write $S = \sqrt{\mathsf{S}(f) \mathsf{S}(g)}$,
then $f * g \leq 1 + S$ pointwise. By \cref{lemma: comparison between relative entropy and spectral energy} (ii) and the definition of $\eta(f; g)$, we have
\begin{align*}
    D(f * g) \geq r(1 + S) \mathsf{S}(f * g) = \frac{\Phi(1 + S)}{S^2} \cdot \eta(f; g) \cdot S^2 = \Phi(1 + S) \eta(f; g).
\end{align*}
This gives the first inequality in \eqref{eq: spectral RREI}. However, this bound depends on $\mathsf{S}(f)$ and $\mathsf{S}(g)$. Applying \cref{lemma: comparison between relative entropy and spectral energy} (i), we have
\begin{align*}
    S = \sqrt{\mathsf{S}(f)\mathsf{S}(g)} \geq \sqrt{(e^{D(f)} - 1) (e^{D(g)} - 1)}.
\end{align*}
Using the fact that $\Phi$ is increasing on $[1, \infty)$ yields the second inequality in \eqref{eq: spectral RREI}.

Next, we prove \cref{cor: identical input spectral RREI}, which is immediate from \cref{thm: spectral RREI} by setting $f = g$. In particular, by the definition of $\Phi$ and Fourier participation ratio $R(\cdot)$ from \eqref{eq: Fourier participation ratio}, we have 
\begin{align*}
    D(f * f) \geq \Phi(e^{D(f)}) \eta(f;f) = \frac{e^{D(f)} \log e^{D(f)} - e^{D(f)} + 1}{R(f)} = \frac{(D(f) - 1)e^{D(f)} + 1}{R(f)}.
\end{align*}

\section[]{Proof of \cref{thm: product asymptotics of near-Haar densities}} \label{app: proof of prodcut asymptotics}

For each $n \in \mathbb{N}$, let $u_n \triangleq f_n - 1$ and $v_n \triangleq g_n - 1$. Then $\|u_n\|_\infty, \|v_n\|_\infty \to 0$. Since both $u_n$ and $v_n$ are mean-zero, we have
\begin{align*}
    u_n * v_n = (f_n - 1) * (g_n - 1) = f_n * g_n - 1.
\end{align*}
By Young's inequality,
\begin{align*}
    \|f_n * g_n - 1\|_\infty & = \|u_n * v_n\|_\infty \leq \|u_n\|_\infty \|v_n\|_1 \leq \|u_n\|_\infty \|v_n\|_\infty \to 0.
\end{align*}
This shows that $f_n * g_n$ converges uniformly to Haar, and hence we can apply \cref{lemma: comparison between relative entropy and spectral energy} (iii) to $f_n$ and $g_n$, together with \cref{lemma: comparison between relative entropy and spectral energy} (ii) with the continuity of $r(\cdot)$ at 1 to $f_n * g_n$ yield
\begin{align*}
    D(f_n) = \frac{1}{2}\mathsf{S}(f_n)(1 + o(1)), \; D(g_n) = \frac{1}{2}\mathsf{S}(g_n)(1 + o(1)), \;
    D(f_n* g_n) = \frac{1}{2}\mathsf{S}(f_n * g_n) (1 + o(1)). 
\end{align*}
Consequently, rearranging the above identities and by \cref{defn: spectral overlap}, we have
\begin{align*}
    \eta(f_n; g_n) = \frac{\mathsf{S}(f_n; g_n)}{\mathsf{S}(f_n)\mathsf{S}(g_n)} = \frac{1}{2}(1+ o(1)) \frac{D(f_n * g_n)}{D(f_n)D(g_n)}.
\end{align*}
In particular, if $\eta(f_n; g_n) \to \eta_0 > 0$, rearranging above yield
\begin{align*}
    D(f_n * g_n) \sim 2 \eta_0 D(f_n) D(g_n).
\end{align*}

\section[]{Proof of \cref{thm: sharp asymptotic RREI under fixed spectral overlap}} \label{app: proof of sharp asymptotic RREI}
We split the proof into two parts: we first establish the lower bound in terms of $a$ and $\eta_0$, then explicitly construct a family of densities that attains the value.

\subsection*{Lower Bound}
We first establish a few estimates on the spectral quantities of $f, g$, and $f * g$. Then combine them later into a lower bound.

\subsubsection*{Uniform convergence from fixed spectral overlap}

We first show that under a fixed positive normalized spectral overlap, the convolution of the densities $f, g$ converges to Haar uniformly as the individual relative entropies vanish, i.e., $\|f * g - 1\|_\infty \to 0$ as $D(f), D(g) \downarrow 0$.

\begin{claim} \label{claim: convolution converge uniform to Haar}
    Fix $\eta_0 > 0$. For non-Haar densities $f, g \in L^2(G, \mu_G)$ with $D(f) = d_1$, $D(g) = d_2$ and $\eta(f; g) = \eta_0$, we have $\|f * g-1\|_\infty \leq \frac{2}{\eta_0}\sqrt{d_1d_2} \to 0$ as $d_1, d_2 \downarrow 0$.
\end{claim}

\begin{proof}[Proof of \cref{claim: convolution converge uniform to Haar}]
    For each non-trivial character $\chi \neq \mathbf{1}$, there exists some $y \in G$ such that $\chi(y) \neq 1$. So by translation invariance of Haar measure,
    \begin{align*}
        \int_G \overline{\chi(x)} \mu_G(dx) & = \int_G \overline{\chi(x+y)} \mu_G(dx) = \int_G \overline{\chi(x) \chi(y)} \mu_G(dx) = \overline{\chi(y)} \int_G \overline{\chi(x)} \mu_G(dx).
    \end{align*}
    Rearranging gives $(1 - \overline{\chi(y)})\int_G \overline{\chi(x)} \mu_G(dx) = 0$, which implies $\int_G \overline{\chi} d\mu_G = 0$ since $\overline{\chi(y)} \neq 1$. Therefore,
    \begin{align*}
        |\widehat{f}(\chi)| = \left|\int_G f\overline{\chi} d\mu_G\right| = \left|\int_G (f-1) \overline{\chi} d\mu_G\right| \leq \int_G |f-1| \underbrace{|\overline{\chi}|}_{=1} d\mu_G = \|f-1\|_1 \leq \sqrt{2d_1},
    \end{align*}
    where the last inequality follows from Pinsker's inequality. It follows that 
    \begin{align*}
        \mathsf{S}(f; g) = \sum_{\chi \neq \mathbf{1}} |\widehat{f}(\chi)|^2 |\widehat{g}(\chi)|^2 \leq 2d_1 \sum_{\chi \neq \mathbf{1}} |\widehat{g}(\chi)|^2 = 2d_1 \mathsf{S}(g).
    \end{align*}
    Applying the same arguments on $g$ and combining yields
    \begin{align*}
        \mathsf{S}(f; g) \leq \min\{2 d_1 \mathsf{S}(g), 2d_2 \mathsf{S}(f)\}.
    \end{align*}
    Combining \eqref{eq: normalized spectral overlap} and the above upper bounds give $\mathsf{S}(f) \leq \frac{2d_1}{\eta_0}$ and $\mathsf{S}(g) \leq \frac{2d_2}{\eta_0}$, respectively. This shows that $\mathsf{S}(f), \mathsf{S}(g) \to 0$ as $d_1, d_2 \downarrow 0$.
    Finally, by Cauchy-Schwarz inequality,
    \begin{align*}
        \|f * g - 1\|_\infty = \|(f-1) * (g-1)\|_\infty \leq \|f-1\|_2 \|g-1\|_2 = \sqrt{\mathsf{S}(f) \mathsf{S}(g)} \leq \frac{2}{\eta_0}\sqrt{d_1d_2} \to 0
    \end{align*}
    as $d_1, d_2 \downarrow 0$.
\end{proof}
Hence, $f * g$ converge to Haar uniformly. By \cref{lemma: comparison between relative entropy and spectral energy} (iii),
\begin{align*}
    D(f * g) = \frac{1}{2}\mathsf{S}(f * g)(1 + o(1)) = \frac{\eta_0}{2}\mathsf{S}(f)\mathsf{S}(g)(1 + o(1)).
\end{align*}
This establishes a connection between $D(f * g)$ and $\mathsf{S}(f), \mathsf{S}(g)$. Next, we develop a relationship between the spectral energies $\mathsf{S}(f), \mathsf{S}(g)$ and the relative entropies $D(f), D(g)$.

\subsubsection*{Energy-entropy comparison}
To obtain a finer comparison between the spectral energies and relative entropies, we decompose the deviation of $f$ and $g$ into small- and large-amplitude components, respectively. In the following, define the truncation threshold $\tau_f \triangleq (\mathsf{S}(f))^{1/4}$, $\tau_g \triangleq (\mathsf{S}(g))^{1/4}$, and let
\begin{align*}
    u \triangleq f - 1, \qquad u_\leq = u\mathbbm{1}\{|u| \leq \tau_f\}, \qquad u_> = u \mathbbm{1}\{|u| > \tau_f\}, \\
    v \triangleq g - 1, \qquad v_\leq = v \mathbbm{1}\{|v| \leq \tau_g\}, \qquad v_> = v \mathbbm{1} \{|v| > \tau_g\}.
\end{align*}
It is clear that $u$ has mean-zero. Since $u_\leq$ and $u_>$ have disjoint support,
\begin{align*}
    \mathsf{S}(f) = \|u\|_2^2 = \|u_{\leq} + u_>\|_2^2 = \|u_\leq\|_2^2 + \|u_>\|_2^2.
\end{align*}
Similarly, $\mathsf{S}(g) = \|v_\leq\|_2^2 + \|v_>\|_2^2$. Next, define the small-amplitude energy fraction of $f$ and $g$ to be 
\begin{align}
    \theta_f \triangleq \frac{\|u_\leq\|_2^2}{\mathsf{S}(f)} \in [0,1], \qquad \theta_g \triangleq \frac{\|v_\leq\|_2^2}{\mathsf{S}(g)} \in [0,1], \label{eq: small-amplitude energy fraction}
\end{align}
which represent the proportion of the spectral energy of $f$ (resp. $g$) contributed by its small-amplitude deviations. Since the comparison in \cref{lemma: comparison between relative entropy and spectral energy} (iii) is only valid for small deviations from the Haar measure, it is desirable to establish a lower bound on the corresponding energy fractions. In particular, the following claim shows that the product of the small-amplitude energy fractions can be lower bounded by the spectral overlap.

\begin{claim} \label{claim: small-amplitude energy fraction bound by spectral overlap}
    Let $\theta_f$ and $\theta_g$ be defined as in \eqref{eq: small-amplitude energy fraction}. Then $\theta_f \theta_g \geq 2 \eta_0 - o(1)$ as $d_1, d_2\downarrow 0$, uniformly over all $(f, g) \in \mathcal E_{a, \eta_0}(d_1, d_2)$.
\end{claim}
\begin{proof}[Proof of \cref{claim: small-amplitude energy fraction bound by spectral overlap}]
    First, we bound $u_\leq$ and $u_>$. On the set $\{|u| > \tau_f\}$, $|u| \leq \frac{|u|^2}{\tau_f}$, so
    \begin{align*}
        \|u_>\|_1 = \int_{\{|u| >\tau_f\}} |u| d\mu_G \leq \int_G \frac{|u|^2}{\tau_f} d\mu_G = \frac{\mathsf{S}(f)}{\tau_f} = (\mathsf{S}(f))^{3/4}.
    \end{align*}
    Therefore, $\frac{\|u_>\|_1}{\sqrt{\mathsf{S}(f)}} \leq (\mathsf{S}(f))^{1/4} \to 0$ as $d_1 \downarrow 0$. On the other hand, we have $\|u_\leq\|_2 \leq \sqrt{\theta_f \mathsf{S}(f)} \leq (\mathsf{S}(f))^{1/2}$. Similarly, $\frac{\|v_>\|_1}{\sqrt{\mathsf{S}(g)}} \to 0$ as $d_2\downarrow 0$ and $\|v_\leq\|_2 \leq (\mathsf{S}(g))^{1/2}$.

    Next, we show that the convolution of the small-amplitude components is asymptotically close to the original convolution in $L^2$. In particular, note that
    \begin{align*}
        u * v - u_{\leq} * v_{\leq} & = u_> * v_{\leq} + u_{\leq} * v_> + u_> * v_> = u_> * v + u_{\leq} * v_>.
    \end{align*}
    Applying reverse triangle inequality, triangle inequality and Young's inequality give
    \begin{align}
        \big|\|u * v\|_2 - \|u_\leq * v_\leq\|_2 \big| & \leq \| u * v - u_{\leq} * v_{\leq}\|_2 \nonumber\\
        & \leq \|u_> * v\|_2 + \|u_{\leq} * v_>\|_2 \nonumber\\
        & \leq \|u_>\|_1 \|v\|_2 + \|u_{\leq}\|_2 \|v_>\|_1 \nonumber \\
        & \leq (\mathsf{S}(f))^{3/4}(\mathsf{S}(g))^{1/2} + (\mathsf{S}(f))^{1/2}(\mathsf{S}(g))^{3/4} \nonumber\\
        & = \sqrt{\mathsf{S}(f) \mathsf{S}(g)} ((\mathsf{S}(f))^{1/4} + (\mathsf{S}(g))^{1/4})) \nonumber \\
        & = o(\sqrt{\mathsf{S}(f)\mathsf{S}(g)}) \label{eq: relation between uv and uvleq}
    \end{align}
    as $d_1, d_2 \downarrow 0$. On the other hand,
    \begin{align}
        \|u * v\|_2 = \|f * g - 1\|_2 = \sqrt{\mathsf{S}(f; g)} = \sqrt{\eta_0}\sqrt{ \mathsf{S}(f)\mathsf{S}(g)}. \label{eq: convolution of u and v}
    \end{align}
    Combining \eqref{eq: relation between uv and uvleq} and \eqref{eq: convolution of u and v}, we must have
    \begin{align}
        \|u_{\leq} * v_{\leq}\|_2 = \sqrt{\mathsf{S}(f)\mathsf{S}(g)} (\sqrt{\eta_0} + o(1)). \label{eq: convolution of uvleq}
    \end{align}

    Although $u$ and $v$ are mean-zero, the small-amplitude component $u_{\leq}$ and $v_{\leq}$ are not in general. In the following let $\overline{u}_\leq = \int_G u_{\leq} d\mu_G$, and let $\widetilde{u}_\leq = u_\leq - \overline{u}_\leq$ and $\overline{u}_> = \int_G u_> d\mu_G$. Since $u$ is mean-zero,
    \begin{align}
        |\overline{u}_\leq| = \left|\int_G u d\mu_G - \int_G u_> d\mu_G\right| \leq \int_G |u_>| d\mu_G = \|u_>\|_1 \leq (\mathsf{S}(f))^{3/4}. \label{eq: upper bound on u-bar}
    \end{align}
    On the other hand,
    \begin{align*}
        \|\widetilde{u}_{\leq}\|_2^2 = \int_G (u_{\leq} - \overline{u}_\leq)^2 d\mu_G = \|u_\leq\|_2^2 - \overline{u}_\leq^2 \leq \|u_{\leq}\|_2^2.
    \end{align*}
    Define $\overline{v}_\leq$ and $\widetilde{v}_\leq$ similarly. Then we also have $|\overline{v}_\leq| \leq (\mathsf{S}(g))^{3/4}$ and $\|\widetilde{v}_\leq\|_2^2 \leq \|v_{\leq}\|_2^2$. Note that $\overline{u}_\leq, \overline{v}_\leq$ are constant, and $\widetilde{u}_\leq, \widetilde{v}_\leq$ are mean-zero,  $\overline{u}_{\leq} * \widetilde{v}_{\leq} = 0 = \widetilde{u}_\leq * \overline{v}_\leq$, and hence
    \begin{align}
        \|u_{\leq} * v_{\leq}\|_2^2 = \|\widetilde{u}_\leq * \widetilde{v}_\leq + \underbrace{\overline{u}_{\leq} * \widetilde{v}_{\leq}}_{=0} + \underbrace{\widetilde{u}_{\leq} * \overline{v}_{\leq}}_{=0} + \overline{u}_\leq * \overline{v}_\leq\|_2^2 = \|\widetilde{u}_\leq * \widetilde{v}_\leq\|_2^2 + \overline{u}_\leq^2 \overline{v}_\leq^2. \label{eq: relating uvleq uvleq-bar uvleq-tilde}
    \end{align}
    From \eqref{eq: upper bound on u-bar}, we know $\frac{\overline{u}_\leq^2\overline{v}_\leq^2}{\mathsf{S}(f)\mathsf{S}(g)} \leq \sqrt{\mathsf{S}(f) \mathsf{S}(g)} \to 0$ as $d_1, d_2 \downarrow 0$. Combining \eqref{eq: convolution of uvleq} and \eqref{eq: relating uvleq uvleq-bar uvleq-tilde} give
    \begin{align}
        \|\widetilde{u}_\leq * \widetilde{v}_\leq\|_2^2 = \mathsf{S}(f) \mathsf{S}(g) (\eta_0 + o(1)). \label{eq: convolution of uvleq-tilde} 
    \end{align}
    
    Now we take a detour to show that for real-valued mean-zero $h, k \in L^2(G, \mu_G)$, $\|h*k\|_2^2 \leq \frac{1}{2}\|h\|_2^2 \|k\|_2^2$. Since $G$ is connected, every non-trivial character $\chi \neq \mathbf{1}$ satisfies $\chi \neq \chi^{-1}$. Applying Plancherel's theorem and conjugate symmetry of real-valued $h$ gives
    \begin{align*}
        2|\widehat{h}(\chi)|^2 = |\widehat{h}(\chi)|^2 + |\overline{\widehat{h}(\chi)}|^2 = |\widehat{h}(\chi)|^2 + |\widehat{h}(\overline{\chi})|^2 \leq \sum_{\chi \neq \mathbf{1}} |\widehat{h}(\chi)|^2 = \|h\|_2^2
    \end{align*}
    Applying Plancherel's identity again gives
    \begin{align}
        \|h * k\|_2^2 = \sum_{\chi \neq \mathbf{1}} |(\widehat{h*k})(\chi)|^2 = \sum_{\chi \neq \mathbf{1}} |\widehat{h}(\chi)|^2 |\widehat{k}(\chi)|^2 \leq \frac{1}{2}\|h\|_2^2\sum_{\chi \neq \mathbf{1}} |\widehat{k}(\chi)|^2 = \frac{1}{2}\|h\|_2^2 \|k\|_2^2. \label{eq: detour lemma}
    \end{align}
    Applying \eqref{eq: detour lemma} with $h = \widetilde{u}_\leq$ and $k = \widetilde{v}_\leq$ gives
    \begin{align*}
        \mathsf{S}(f) \mathsf{S}(g) (\eta_0 + o(1)) = \|\widetilde{u}_\leq * \widetilde{v}_\leq \|_2^2 \leq \frac{1}{2}\|\widetilde{u}_\leq\|_2^2 \|\widetilde{v}_\leq\|_2^2  \leq \frac{1}{2}\|u_\leq\|_2^2 \|v_\leq\|_2^2 = \frac{1}{2}\theta_f \theta_g\mathsf{S}(f)\mathsf{S}(g).
    \end{align*}
    Dividing both sides by $\mathsf{S}(f)\mathsf{S}(g)$ and rearranging yield $\theta_f \theta_g \geq 2\eta_0 - o(1)$.
\end{proof}

Recall that we can write $f = 1 + u = 1 + u_\leq + u_>$. Since $u_\leq$ and $u_>$ have disjoint support and $\Phi(1) = 0$,
\begin{align}
    \Phi(1 + u_\leq + u_>) = \Phi(1 + u_\leq)\mathbbm{1}_{\{u_\leq \neq 0\}} + \Phi(1 + u_>) \mathbbm{1}_{\{u_> \neq 0\}} = \Phi(1+u_\leq) + \Phi(1 + u_>). \label{eq: decompose Phi}
\end{align}
By Taylor expansion, $\Phi$ expands as $\Phi(1 + t) = \frac{1}{2}t^2 + O(|t|^3)$. As $|u_\leq| \leq \tau_f \to 0$,
\begin{align}
    \int_G \Phi(1 + u_\leq) d\mu_G = \int_G \frac{1}{2} u_\leq^2 + O(\tau_f u_\leq^2) d\mu_G = \frac{1}{2}\|u_\leq\|_2^2 + O(\tau_f  \|u_\leq\|_2^2) = (\frac{1}{2} + o(1))\theta_f\mathsf{S}(f) \label{eq: Phi(1+uleq)}
\end{align}
since $\tau_f \to 0$ as $d_1 \downarrow 0$. On the other hand, $u_>$ is either 0 or $f-1$. Since $f \geq a$, we always have $1 + u_> \geq a$. Also, recall that $r(t)$ is decreasing, so 
\begin{align}
    \int_G \Phi(1 + u_>)d\mu_G = \int_G r(1 + u_>) (1 + u_>-1)^2 d\mu_G \leq r(a)\int_G u_>^2 d\mu_G = r(a)(1 - \theta_f)\mathsf{S}(f). \label{eq: Phi(1+u>)} 
\end{align}
Combining \eqref{eq: decompose Phi}, \eqref{eq: Phi(1+uleq)}, and \eqref{eq: Phi(1+u>)}, we have
\begin{align}
    \frac{D(f)}{\mathsf{S}(f)} & = \frac{1}{\mathsf{S}(f)}\int_G \Phi(1 + u_\leq + u_>) d\mu_G = \frac{1}{\mathsf{S}(f)}\int_G \Phi(1 + u_\leq) + \Phi(1 + u_>) d\mu_G \nonumber \\
    & \leq\left(\tfrac{1}{2} + o(1)\right)\theta_f + r(a)(1 - \theta_f) = r(a) - \left(r(a)-\tfrac{1}{2}\right)\theta_f + o(1). \label{eq: estimate of D(f)/S(f)}
\end{align}
Applying the same arguments to $g = 1 + v_\leq + v_>$, we obtain
\begin{align}
    \frac{D(g)}{\mathsf{S}(g)} \leq r(a) - \left(r(a)-\tfrac{1}{2}\right)\theta_g + o(1). \label{eq: estimate of D(g)/S(g)}
\end{align}

\subsubsection*{Derivation of the lower bound}
Now we are ready to combine the above estimates to establish the lower bound. From \eqref{eq: estimate of D(f)/S(f)} and \eqref{eq: estimate of D(g)/S(g)}, and by AM-GM inequality,
\begin{align*}
    \frac{d_1d_2}{\mathsf{S}(f)\mathsf{S}(g)} & \leq  \left(r(a) - \left(r(a)-\tfrac{1}{2}\right)\theta_f + o(1)\right)\left(r(a) - \left(r(a)-\tfrac{1}{2}\right)\theta_g + o(1)\right) \\
    & = (r(a))^2 - r(a)\left(r(a) -\tfrac{1}{2}\right) (\theta_f + \theta_g) + \left(r(a)-\tfrac{1}{2}\right)^2 \theta_f\theta_g + o(1) \\
    & \leq (r(a))^2 - 2r(a)\left(r(a) -\tfrac{1}{2}\right)\sqrt{\theta_f\theta_g}+ \left(r(a)-\tfrac{1}{2}\right)^2 \theta_f\theta_g + o(1) \\
    & = \left(r(a) - \left(r(a) - \tfrac{1}{2}\right)\sqrt{\theta_f\theta_g}\right)^2 + o(1).
\end{align*}
Note that the function $t\mapsto (r(a) - (r(a)-1/2)\sqrt{t})^2$ is decreasing on $[0,1]$. Applying \cref{claim: small-amplitude energy fraction bound by spectral overlap} and taking the reciprocal yields
\begin{align*}
    \frac{\mathsf{S}(f)\mathsf{S}(g)}{d_1d_2} \geq \left(\left(r(a) - \left(r(a) -\tfrac{1}{2}\right)\sqrt{2\eta_0}\right)^2 + o(1)\right)^{-1}.
\end{align*}
Finally, recall that $\frac{D(f*g)}{d_1d_2} = \frac{\eta_0}{2} \cdot \frac{\mathsf{S}(f)\mathsf{S}(g)}{d_1d_2}(1 + o(1))$, and the above analysis hold uniformly over all pairs of $(f,g) \in \mathcal E_{a,\eta_0}(d_1, d_2)$, taking $d_1, d_2\downarrow 0$ gives
\begin{align}
    \liminf_{d_1, d_2\downarrow 0} \inf_{(f,g) \in \mathcal E_{a,\eta_0}(d_1, d_2)} \frac{D(f*g)}{d_1d_2} \geq \frac{\eta_0}{2} \left(r(a) - \left(r(a) - \tfrac{1}{2}\right)\sqrt{2\eta_0}\right)^{-2} = K(a, \eta_0). \label{eq: lower bound limit}
\end{align}

\subsection*{Upper Bound}

We construct a pair of densities $(f,g) \in \mathcal E_{a, \eta_0}(d_1, d_2)$ for every sufficiently small 
pair of $(d_1, d_2)$, such that the family of $\{(f,g)\}$ attains the value in \eqref{eq: lower bound limit} asymptotically.

We first show that it suffices to consider a construction on the torus $\mathbb{T}$ by the following reduction. Since $G$ is non-trivial and connected, there is a non-trivial continuous character $\pi : G \to \mathbb{T}$. The image $\mathrm{im}(\pi)$ is a non-trivial connected compact abelian subgroup of $\mathbb{T}$, hence must be $\mathbb{T}$. In other words, $\pi$ pushes the normalized Haar measure on $G$ to the normalized Haar measure on $\mathbb{T}$. For densities $F, H \in L^2(\mathbb{T}, \mu_\mathbb{T})$ on $\mathbb{T}$, define $f \triangleq F \circ \pi$, $g \triangleq H \circ \pi$, then
\begin{align*}
    D(f) & = \int_G \Phi(F(\pi(x))) \mu_G(dx) = \int_{\mathbb{T}} \Phi(F(x)) \mu_{\mathbb{T}}(dx) = D(F),\\
    \mathsf{S}(f) & = \int_G |F(\pi(x)) - 1|^2 \mu_G(dx) = \int_{\mathbb{T}} |F(x) - 1|^2 \mu_{\mathbb{T}}(dx) = \mathsf{S}(F).
\end{align*}
Similarly, $D(g) = D(H)$ and $\mathsf{S}(g) = \mathsf{S}(H)$. Next, we have
\begin{align*}
    (f * g)(x) & = \int_G F(\pi(y)) H(\pi(x-y)) \mu_G(dy) = \int_G F(\pi(y)) H(\pi(x) - \pi(y)) \mu_G(dy) \\
    & = \int_{\mathbb{T}} F(t) H(\pi(x) - t) \mu_{\mathbb{T}}(dt) = (F*H)(\pi(x)) = ((F*H) \circ \pi) (x),
\end{align*}
so $\mathsf{S}(f; g) = \mathsf{S}(F; H)$ and $\eta(f; g) = \eta(F; H)$. It follows that a construction on $\mathbb{T}$ is sufficient from the above reduction. In the following, we view $\mathbb{T} = \mathbb{R} / \mathbb{Z}$ by $[0,1)$.

We consider the simpler case separately, when $\eta_0 = 1/2$. Let
\begin{align*}
    f(x) = 1 + \varepsilon_1 \cos(2\pi x), \qquad g(x) = 1 + \varepsilon_2 \cos(2\pi x).
\end{align*}
Then $\eta(f; g) = 1/2$. By continuity, their amplitudes can be chosen to attain $D(f) = d_1$ and $D(g) = d_2$ for all sufficiently small $d_1, d_2 > 0$. Also, taking $\varepsilon_i$ sufficiently small gives $f ,g \geq a$. Applying \cref{thm: product asymptotics of near-Haar densities} gives
\begin{align*}
    \lim_{d_1, d_2\downarrow 0} \frac{D(f*g)}{d_1d_2} = 1 = K(a, 1/2).
\end{align*}
Therefore, in the remaining of the proof, it suffices to consider $\eta_0 \in (0,1/2)$.

\subsubsection*{Construction of an auxiliary family}
Throughout this subsection, all asymptotic relations are understood with respect to $\varepsilon \downarrow 0$, unless specified otherwise. Since $a < 1$, we can find $\delta > 0$ and sufficiently small $\varepsilon > 0$ such that 
\begin{align*}
    \ell \triangleq \ell_\varepsilon \triangleq \frac{a}{1-\varepsilon} \in [0,1), \qquad \Delta \triangleq \Delta_{\varepsilon, \delta} \triangleq \frac{\delta \varepsilon^2}{(1 - \ell_\varepsilon)^2} \in (0,1).
\end{align*}
Define the auxiliary function $h \triangleq h_{\varepsilon, \delta}$ on $\mathbb{T}$ by
\begin{align*}
    h(x) \triangleq h_{\varepsilon,\delta}(x) = \begin{cases}
        \ell_\varepsilon, & 0 \leq x < \Delta_{\varepsilon, \delta}, \\
        H_{\varepsilon, \delta}, & \Delta_{\varepsilon,\delta} \leq x < 1,
    \end{cases} \qquad H_{\varepsilon, \delta} \triangleq \frac{1 - \ell_\varepsilon\Delta_{\varepsilon,\delta}}{1 - \Delta_{\varepsilon,\delta}}.
\end{align*}
By our choice of $\varepsilon$ and $\delta$, $h_{\varepsilon,\delta}$ is non-negative. Also, it is a density on $\mathbb{T}$ as
\begin{align*}
    \int_{\mathbb{T}} h_{\varepsilon,\delta}(x) \mu_{\mathbb{T}}(dx) = \ell_\varepsilon\cdot \Delta_{\varepsilon,\delta} + \left( \frac{1 - \ell_\varepsilon \Delta_{\varepsilon,\delta}}{1 - \Delta_{\varepsilon,\delta}}\right) \cdot (1 - \Delta_{\varepsilon,\delta}) = 1.
\end{align*}
Write $\widetilde{h}_{\varepsilon,\delta}(x) = h_{\varepsilon,\delta}(4x)$, where the multiplication is taken modulo 1. Define
\begin{align}
    f(x) \triangleq f_{\varepsilon,\delta}(x) \triangleq p_{\varepsilon}(x) \widetilde{h}_{\varepsilon,\delta}(x), \qquad p_{\varepsilon}(x) \triangleq 1 + \varepsilon\cos(2\pi x).
\end{align}
Since $\widetilde{h}_{\varepsilon,\delta}$ is $1/4$-periodic, it is orthogonal to $\cos(2\pi x)$. Consequently,
\begin{align}
    \int_{\mathbb{T}} f_{\varepsilon,\delta} d\mu_{\mathbb{T}} = \int_{\mathbb{T}} \widetilde{h}_{\varepsilon,\delta} d\mu_{\mathbb{T}} + \varepsilon \underbrace{\int_{\mathbb{T}} \cos(2\pi x) \widetilde{h}_{\varepsilon,\delta}(x)\mu_{\mathbb{T}}(dx)}_{=0} = 
    \int_{\mathbb{T}} \widetilde{h}_{\varepsilon,\delta} d\mu_{\mathbb{T}} = 1. \label{eq: f has mean 1}
\end{align}
since $\widetilde{h}_{\varepsilon,\delta}$ is $1/4$-periodic and the map $x \mapsto 4x \;(\text{mod } 1)$ preserves the normalized Haar measure. Furthermore, $f \in [a,b]$ for sufficiently small $\varepsilon$ as
\begin{align*}
     a = (1 - \varepsilon) \ell_{\varepsilon} \leq f_{\varepsilon,\delta}(x) = (1 + \varepsilon \cos(2\pi x))\widetilde{h}_{\varepsilon,\delta}(x) \leq (1 + \varepsilon)\frac{1 - \ell_{\varepsilon} \Delta_{\varepsilon,\delta}}{1 - \Delta_{\varepsilon,\delta}} = 1 + O(\varepsilon)
\end{align*}
which also implies that $f_{\varepsilon,\delta}$ is a density by \eqref{eq: f has mean 1}.

\subsubsection*{Energy and entropy estimates}
Now, we analyze the spectral energy and relative entropy of $f_{\varepsilon,\delta}$, which reduces to estimate the corresponding quantities on $p_{\varepsilon}$ and $h_{\varepsilon,\delta}$. First note that $\Delta_{\varepsilon,\delta} = O(\varepsilon^2)$, so
\begin{align}
    \mathsf{S}(h_{\varepsilon,\delta}) & = \int_{\mathbb{T}} (h_{\varepsilon,\delta}(x) - 1)^2 \mu_{\mathbb{T}}(dx) = \Delta_{\varepsilon,\delta}(\ell_\varepsilon-1)^2 + (1 - \Delta_{\varepsilon,\delta}) (H_{\varepsilon,\delta} - 1)^2\nonumber \\
    & = \frac{(1 - \ell_{\varepsilon})^2\Delta_{\varepsilon,\delta}}{1 - \Delta_{\varepsilon,\delta}} = 
    \frac{\delta \varepsilon^2}{1 - \Delta_{\varepsilon,\delta}} = \delta\varepsilon^2 (1 + O(\Delta_{\varepsilon,\delta})) = \delta \varepsilon^2 + O(\varepsilon^4). \label{eq: spectral energy of h}
\end{align}
On the other hand, we can write $p_{\varepsilon}(x) = 1 + \frac{\varepsilon}{2} e^{2\pi ix} + \frac{\varepsilon}{2}e^{-2\pi ix}$, thus for every $k \in \mathbb{Z}$,
\begin{align*}
    \widehat{f}_{\varepsilon,\delta}(4k) = \widehat{h}_{\varepsilon,\delta}(k), \qquad \widehat{f}_{\varepsilon,\delta}(4k+1) = \frac{\varepsilon}{2}\widehat{h}_{\varepsilon,\delta}(k), \qquad \widehat{f}_{\varepsilon,\delta}(4k-1) = \frac{\varepsilon}{2}\widehat{h}_{\varepsilon,\delta}(k).
\end{align*}
By Plancherel's theorem,
\begin{align}
    \mathsf{S}(f_{\varepsilon,\delta}) & = \sum_{k \neq 0} |\widehat{f}_{\varepsilon,\delta}(k)|^2 = \sum_{k \neq 0} |\widehat{h}_{\varepsilon,\delta}(k)|^2 + 2 \sum_{k \in \mathbb{Z}} \left|\frac{\varepsilon}{2}\widehat{h}_{\varepsilon,\delta}(k)\right|^2 \nonumber \\
    & = \mathsf{S}(h_{\varepsilon,\delta}) + \frac{\varepsilon^2}{2}\sum_{k \in \mathbb{Z}} |\widehat{h}_{\varepsilon,\delta}(k)|^2 = \mathsf{S}(h_{\varepsilon,\delta}) + \frac{\varepsilon^2}{2}(1 + \mathsf{S}(h_{\varepsilon,\delta})) \nonumber \\ 
    & = \delta \varepsilon^2 + O(\varepsilon^4) + \frac{\varepsilon^2}{2} (1 + \delta\varepsilon^2 + O(\varepsilon^4)) = \varepsilon^2 \left(\delta + \tfrac{1}{2} + O(\varepsilon^2)\right). \label{eq: estimate spectral energy of f}
\end{align}

Next, we investigate the relative entropy of $f_{\varepsilon,\delta}$, we first derive estimates on the $D(h_{\varepsilon,\delta})$ and $D(p_{\varepsilon})$, respectively. Observe that $H_{\varepsilon,\delta} - 1 = \frac{(1- \ell_\varepsilon)\Delta_{\varepsilon,\delta}}{1 - \Delta_{\varepsilon,\delta}} = O(\varepsilon^2)$, 
\begin{align*}
    \Phi(H_{\varepsilon,\delta}) = \Phi(1 + H_{\varepsilon,\delta} - 1) = \Phi(1 + O(\varepsilon^2)) = O(\varepsilon^4)
\end{align*}
by Taylor expansion of $\Phi$, so we can upper bound
\begin{align}
    D(\widetilde{h}_{\varepsilon,\delta}) & = D(h_{\varepsilon,\delta}) = \int_{\mathbb{T}} \Phi(h_{\varepsilon,\delta}(x)) \mu_{\mathbb{T}}(dx) = \Delta_{\varepsilon,\delta}\Phi(\ell_{\varepsilon}) + (1 - \Delta_{\varepsilon,\delta})\Phi(H_{\varepsilon,\delta}) \nonumber \\
    & = \Delta_{\varepsilon,\delta} r(\ell_{\varepsilon}) (1 - \ell_{\varepsilon})^2 + O(\varepsilon^4) = \delta\varepsilon^2 r(\ell_\varepsilon) + O(\varepsilon^4) = r(a) \delta \varepsilon^2 + o(\varepsilon^2) \label{eq: upper bound of D(tilde-h)}
\end{align}
by continuity of $r$, and $\ell_{\varepsilon} \to a$ as $\varepsilon\downarrow 0$. Note that $\|p_\varepsilon - 1\|_\infty = \varepsilon \downarrow 0$, from \cref{lemma: comparison between relative entropy and spectral energy} (iii),
\begin{align}
    D(p_\varepsilon) = \frac{1}{2}\mathsf{S}(p_\varepsilon)(1 + o(1)) = \frac{1}{2}(1 + o(1)) \int_{\mathbb{T}} \varepsilon^2 \cos^2(2\pi x) \mu_{\mathbb{T}}(dx) = \frac{\varepsilon^2}{4}(1 + o(1)). \label{eq: upper bound of D(p)}
\end{align}
As $f_{\varepsilon,\delta}(x) = p_{\varepsilon}(x) \widetilde{h}_{\varepsilon,\delta}(x)$, we decompose the relative entropy into
\begin{align}
    D(f_{\varepsilon,\delta}) & =  \int_{\mathbb{T}} p_\varepsilon \widetilde{h}_{\varepsilon,\delta} \log (p_\varepsilon\widetilde{h}_{\varepsilon,\delta}) d\mu_{\mathbb{T}}\nonumber \\
    & =\int_{\mathbb{T}} p_\varepsilon \widetilde{h}_{\varepsilon,\delta}\log \widetilde{h}_{\varepsilon,\delta} d\mu_{\mathbb{T}} + \int_{\mathbb{T}} \widetilde{h}_{\varepsilon,\delta} p_\varepsilon \log p_\varepsilon d\mu_{\mathbb{T}} \nonumber \\
    & = \underbrace{\int_{\mathbb{T}} p_\varepsilon \widetilde{h}_{\varepsilon,\delta}\log \widetilde{h}_{\varepsilon,\delta} d\mu_{\mathbb{T}}}_{T_1} + \underbrace{\int_{\mathbb{T}} (\widetilde{h}_{\varepsilon,\delta} - 1) p_\varepsilon \log p_\varepsilon d\mu_{\mathbb{T}}}_{T_2} + D(p_\varepsilon). \label{eq: decomposition of D(f)}
\end{align}
For $T_1$, observe that $\cos(2\pi x)$ is orthogonal to $\widetilde{h}_{\varepsilon,\delta}\log\widetilde{h}_{\varepsilon,\delta}$, which is also $1/4$-periodic,
\begin{align*}
    T_1 & = \int_{\mathbb{T}} p_\varepsilon \widetilde{h}_{\varepsilon,\delta}\log \widetilde{h}_{\varepsilon,\delta} d\mu_{\mathbb{T}} \\
    & = \int_{\mathbb{T}} \widetilde{h}_{\varepsilon,\delta} \log \widetilde{h}_{\varepsilon,\delta} d\mu_{\mathbb{T}} + \varepsilon\int_{\mathbb{T}} \cos(2\pi x) \widetilde{h}_{\varepsilon,\delta} \log \widetilde{h}_{\varepsilon,\delta} d\mu_{\mathbb{T}} \\
    & = D(\tilde{h}_{\varepsilon,\delta}) = D(h_{\varepsilon,\delta}).
\end{align*}
On the other hand, as $p_\varepsilon = 1 + O(\varepsilon)$, $\|p_\varepsilon\log p_\varepsilon\|_\infty = O(\varepsilon)$. Then by triangle inequality,
\begin{align*}
    |T_2| & \leq \int_{\mathbb{T}} |\widetilde{h}_{\varepsilon,\delta} - 1||p_\varepsilon \log p_\varepsilon| d\mu_{\mathbb{T}} \leq \int_{\mathbb{T}} |\widetilde{h}_{\varepsilon,\delta} -1| \|p_\varepsilon\log p_\varepsilon\|_\infty d\mu_{\mathbb{T}} \\
    & = \|\widetilde{h}_{\varepsilon,\delta} - 1\|_1 \|p_\varepsilon\log p_\varepsilon\|_\infty = \|h_{\varepsilon,\delta} - 1\|_1 O(\varepsilon) \\
    & = (\Delta_{\varepsilon,\delta}(1 - \ell_{\varepsilon}) + (1 - \Delta_{\varepsilon,\delta})(H_{\varepsilon,\delta} - 1))O(\varepsilon) = 2 \Delta_{\varepsilon,\delta}(1 - \ell_{\varepsilon}) O(\varepsilon) = O(\varepsilon^3).
\end{align*}
Combining \eqref{eq: decomposition of D(f)}, \eqref{eq: upper bound of D(tilde-h)}, and \eqref{eq: upper bound of D(p)}, we have
\begin{align}
    D(f_{\varepsilon,\delta}) = D(h_{\varepsilon,\delta}) + D(p_\varepsilon) + O(\varepsilon^3) = \frac{\varepsilon^2}{4} + r(a) \delta \varepsilon^2 + o(\varepsilon^2) = \varepsilon^2    \left(\tfrac{1}{4} + r(a)\delta+ o(1)\right). \label{eq: estimate relative entropy of f}
\end{align}

\subsubsection*{Constraint tuning and achievability}
Let $\varepsilon_1, \varepsilon_2 > 0$, and let $    f(x) = p_{\varepsilon_1}(x) \widetilde{h}_{\varepsilon_1,\delta}(x)$, $g(x) = p_{\varepsilon_2}(x) \widetilde{h}_{\varepsilon_2,\delta}(x)$. In the following, write $h_1 = \widetilde{h}_{\varepsilon_1,\delta}$ and $h_2 = \widetilde{h}_{\varepsilon_2,\delta}$. For $i = 1,2$ and $0 \neq k \in \mathbb{Z}$,
\begin{align*}
    |\widehat{h}_i(k)| & = \left|\int_{\mathbb{T}} (h_i - 1) e^{-2\pi ikx} d\mu_{\mathbb{T}}(dx)\right| \leq \|h_i - 1\|_1 = O(\varepsilon_i^2).
\end{align*}
So $\sup_{0 \neq k \in \mathbb{Z}} |\widehat{h}_i(k)|^2 = O(\varepsilon_i^4)$. Also, recall \eqref{eq: spectral energy of h} that $\mathsf{S}(h_i) = O(\varepsilon_i^2)$, by Plancherel's theorem,
\begin{align*}
    \mathsf{S}(h_1; h_2) = \sum_{0 \neq k \in \mathbb{Z}} |\widehat{h}_1(k)|^2 |\widehat{h}_2(k)|^2 \leq \sup_{0 \neq k \in \mathbb{Z}} |\widehat{h}_1(k)|^2 \sum_{0 \neq k \in \mathbb{Z}} |\widehat{h}_2(k)|^2 = O(\varepsilon_1^4 \varepsilon_2^2).
\end{align*}
Reversing the role of $h_1$ and $h_2$ gives $\mathsf{S}(h_1; h_2) \leq \min\{O(\varepsilon_1^4\varepsilon_2^2), O(\varepsilon_1^2\varepsilon_2^4)\} = o(\varepsilon_1^2\varepsilon_2^2)$. Next,
\begin{align*}
    \mathsf{S}(f; g) & = \mathsf{S}(f * g) = \sum_{0 \neq k \in \mathbb{Z}} |\widehat{h}_1(k)|^2 |\widehat{h}_2(k)|^2 + 2 \sum_{0 \neq k \in \mathbb{Z}} \left|\frac{\varepsilon}{2}\widehat{h}_1(k)\right|^2 \left|\frac{\varepsilon}{2}\widehat{h}_2(k)\right|^2 \\
    & = \mathsf{S}(h_1; h_2) + \frac{\varepsilon_1^2\varepsilon_2^2}{8} \left( 1 + \sum_{0 \neq k \in\mathbb{Z}} |\widehat{h}_1(k)|^2|\widehat{h}_2(k)|^2\right) \\
    & = o(\varepsilon_1^2 \varepsilon_2^2) + \frac{\varepsilon_1^2\varepsilon_2^2}{8}(o(\varepsilon_1^2 \varepsilon_2^2) + 1) = \frac{\varepsilon_1^2\varepsilon_2^2}{8}(1 + o(1)).
\end{align*}
Therefore, the normalized spectral overlap satisfies
\begin{align}
    \eta(f; g) = \frac{\mathsf{S}(f;g)}{\mathsf{S}(f) \mathsf{S}(g)} = \frac{\frac{\varepsilon_1^2\varepsilon_2^2}{8}(1 + o(1))}{\varepsilon_1^2(\delta+\tfrac{1}{2} + o(1)) \varepsilon_2^2 (\delta+ \tfrac{1}{2} + o(1))} = \frac{1}{8(\delta+ \tfrac{1}{2})^2} + o(1). \label{eq: estimate of spectral overlap}
\end{align}
Consequently, choosing $\delta_0 = \tfrac{1}{2}(\tfrac{1}{\sqrt{2\eta_0}} - 1)$ gives $\eta(f; g) \to \eta_0$. However, the preceding analysis only shown that suitable choices of $\varepsilon_1, \varepsilon_2, \delta$ would achieve the prescribed constraints in \eqref{eq: collection of densities with prescribed parameters} asymptotically. We now show that the parameters can be chosen such that the constraints $D(f) = d_1$, $D(g) = d_2$, and $\eta(f;g) = \eta_0$ can be all satisfied.

Fix a compact interval $I \subset (0, \infty)$ such that $\delta_0$ is in its interior. The integral \eqref{eq: decomposition of D(f)} is smooth jointly in $(\varepsilon,\delta) $ near $\varepsilon = 0$. Hence, by Taylor expansion, we have
\begin{align*}
    \partial_\varepsilon D(f_{\varepsilon,\delta}) = 2\varepsilon\left(\tfrac{1}{4} + r(a) \delta\right) + O(\varepsilon^2) > 0 
\end{align*}
uniformly for $\delta \in I$, for sufficiently small $\varepsilon > 0$. Thus, by continuity and monotonicity, IVT gives continuous choices of $\varepsilon_1(\delta)$ and $\varepsilon_2(\delta)$ satisfying $D(f_{\varepsilon_1(\delta),\delta}) = d_1$ and $D(f_{\varepsilon_2(\delta),\delta}) = d_2$, respectively. Therefore, the resulting normalized spectral overlap $\eta(f; g)$ is still continuous in $\delta$ and converges uniformly on $I$ to 
\begin{align*}
    \frac{1}{8(\delta+\tfrac{1}{2})^2}.
\end{align*} 
Since this function is decreasing in $\delta$ and equals $\eta_0$ at $\delta_0$, applying IVT again gives a choice of $\delta$ that satisfies the overlapping constraint, and the uniform convergence implies $\delta \to \delta_0$ as $d_1, d_2\downarrow 0$.


Finally, we show that the constructed $(f, g)$ gives a matching upper bound, i.e., $\frac{D(f*g)}{d_1d_2}\to K(a,\eta_0)$ as $d_1,d_2\downarrow 0$. From \eqref{eq: estimate relative entropy of f}, we know that $\varepsilon_i$ are chosen of order $\sqrt{d_i}$ for $i = 1,2$, so $\varepsilon_1, \varepsilon_2 \to 0$ as $d_1, d_2\downarrow 0$. Recall from \eqref{eq: estimate spectral energy of f},
\begin{align*}
    \mathsf{S}(f) = \varepsilon_1^2(\delta + \tfrac{1}{2} + o(1)) \to 0, \qquad \mathsf{S}(g) = \varepsilon_2^2(\delta+ \tfrac{1}{2} + o(1)) \to 0,
\end{align*}
$\|f * g - 1\|_\infty \leq \sqrt{\mathsf{S}(f)\mathsf{S}(g)} \to 0$, so by \cref{lemma: comparison between relative entropy and spectral energy} (iii), \eqref{eq: estimate of spectral overlap}, and \eqref{eq: estimate relative entropy of f}
\begin{align*}
    D(f*g) & = \frac{1}{2}\mathsf{S}(f*g) (1 + o(1)) = \frac{\varepsilon_1^2\varepsilon_2^2}{16} (1 + o(1)), \\
     D(f) D(g) & = \varepsilon_1^2(\tfrac{1}{4} + r(a) \delta + o(1)) \varepsilon_2^2(\tfrac{1}{4} + r(a) \delta + o(1)) = \varepsilon_1^2\varepsilon_2^2 (\tfrac{1}{4} + r(a)\delta)^2 (1 + o(1)), 
\end{align*}
Therefore, by substituting $\delta_0 = \tfrac{1}{2}\left(\tfrac{1}{\sqrt{2\eta_0}} - 1\right)$ and rearranging the terms give
\begin{align*}
    \frac{D(f*g)}{d_1d_2} & = \frac{1+o(1)}{16(\tfrac{1}{4} + r(a)\delta)^2} \to \frac{1}{16(\tfrac{1}{4} + r(a) \delta_0)^2} \\
    & = \frac{\eta_0}{2}\left(r(a) - \sqrt{2\eta_0} \left(r(a) -\tfrac{1}{2}\right) \right)^{-2} = K(a, \eta_0).
\end{align*}
Combining with the lower bound \eqref{eq: lower bound limit}, we obtain the desired conclusion
\begin{align*}
    \lim_{d_1, d_2 \downarrow 0} \inf_{(f,g) \in \mathcal E_{a,\eta_0}(d_1, d_2)} \frac{D(f*g)}{d_1d_2} = K(a,\eta_0) = \frac{\eta_0}{2}\left(r(a) - \sqrt{2\eta_0} \left(r(a) -\tfrac{1}{2}\right) \right)^{-2}.
\end{align*}
\section[]{Proof of \cref{thm: Sobolev RREI}} \label{app: proof of Sobolev RREI}
We split the proof into two parts: we first establish the lower bound by deriving a Sobolev-constrained spectral estimate, then prove the optimality of the exponent order by explicitly construct a family of densities that attains the corresponding asymptotic order.

\subsection*{Lower bound}
We first derive a lower bound on $\mathsf{S}(f; f)$ in terms of the spectral energy and Sobolev energy. Then, we combine these estimates to establish the desired RREI. 

\subsubsection*{Sobolev-constrained spectral estimate}
We first establish a lower bound for $\mathsf{S}(f; f)$ in terms of $\mathsf{S}(f)$ and $E_s(f)$. For $t > \frac{E_s(f)}{\mathsf{S}(f)}$,
\begin{align*}
    t\mathsf{S}(f) - E_s(f) & = \sum_{0 \neq k \in\mathbb{Z}^d} t |\widehat{f}(k)|^2 - \sum_{0\neq k \in\mathbb{Z}^d} |k|^{2s} |\widehat{f}(k)|^2 = \sum_{0 \neq k \in \mathbb{Z}^d} (t - |k|_2^{2s}) |\widehat{f}(k)|^2 \\
    & \leq \sum_{0 \neq k \in \mathbb{Z}^d} (t-|k|_2^{2s})_+ |\widehat{f}(k)|^2 \leq \sqrt{\sum_{0 \neq k \in \mathbb{Z}^d} [(t-|k|_2^{2s})_+]^2}\sqrt{\sum_{0 \neq k \in \mathbb{Z}^d} |\widehat{f}(k)|^4} \\
    & \leq \sqrt{\mathsf{S}(f;f)}\sqrt{\sum_{0 \neq k \in \mathbb{Z}^d} [(t-|k|_2^{2s})_+]^2}.
\end{align*}
Since $t\mathsf{S}(f) - E_s(f) > 0$, squaring and rearranging gives
\begin{align}
    \mathsf{S}(f;f) \geq \frac{(t\mathsf{S}(f) - E_s(f))^2}{\sum_{0 \neq k \in \mathbb{Z}^d} [(t-|k|_2^{2s})_+]^2}. \label{eq: lower bound of S(f;f) Sobolev}
\end{align}
Next, we upper bound the denominator. Define the counting function $N(u) \triangleq |\{0 \neq k \in \mathbb{Z}^d: |k|_2^{2s} \leq u\}|$. For $u \geq 1$, each coordinate of a point on the integer lattice that is counted by $N(u)$ has absolute value at most $u^{1/2s}$, recall that $\alpha \triangleq d/2s$,
\begin{align*}
    N(u) \leq (2 \lfloor u^{1/2s}\rfloor + 1)^d - 1 \leq (3u^{1/2s})^d \leq 3^d u^\alpha.
\end{align*}
For $u < 1$, clearly $N(u) = 0$. So $N(u) \leq 3^d u^\alpha$ for all $u \geq 0$. For $k \neq 0$ such that $|k|_2^{2s} \leq t$, we can write $[(t - |k|_2^{2s})_+]^2 = \int_0^t 2(t-u) \mathbbm{1}_{\{|k|_2^{2s} \leq u\}} du$. For $|k|_2^{2s} > t$, both sides are zero. So we have
\begin{align*}
    \sum_{0 \neq k \in \mathbb{Z}^d} [(t - |k|_2^{2s})_+]^2 & = \int_0^t 2(t-u) \sum_{0\neq k \in \mathbb{Z}^d} \mathbbm{1}_{\{|k|_2^{2s} \leq u\}} du = \int_0^t 2(t-u) N(u) du \\
    & \leq 2\cdot 3^d \int_0^t (t-u) u^\alpha du = \frac{2\cdot 3^d}{(\alpha + 1)(\alpha + 2)}t^{\alpha + 2}.
\end{align*}
Combining with \eqref{eq: lower bound of S(f;f) Sobolev} yield
\begin{align}
    \mathsf{S}(f;f) \geq \frac{(\alpha + 1)(\alpha + 2)}{2 \cdot 3^d} \cdot \frac{(t\mathsf{S}(f) - E_s(f))^2}{t^{\alpha + 2}}. \label{eq: lower bound of S(f;f) in t}
\end{align}
Since this holds for any $t > \frac{E_s(f)}{\mathsf{S}(f)}$, we can optimize over $t$ to obtain a tighter lower bound. The optimum of right-hand side of \eqref{eq: lower bound of S(f;f) in t} is attained at $t^* = \frac{(\alpha+2)E_s(f)}{\alpha \mathsf{S}(f)}$, substituting yields

\begin{align}
    \mathsf{S}(f; f) \geq \frac{2(\alpha+1)\alpha^\alpha}{3^d(\alpha+2)^{\alpha +1}} \cdot \frac{(\mathsf{S}(f))^{2+\alpha}}{(E_s(f))^\alpha} = \kappa_{d,s} \frac{(\mathsf{S}(f))^{2+\alpha}}{(E_s(f))^\alpha}, \label{eq: refined lower bound for S(f;f)}
\end{align}
where $\kappa_{d,s}$ is defined as in \eqref{eq: Sobolev RREI}. 

\subsubsection*{Translation to relative entropy}
It remains to translate the above bounds to a bound for the relative entropy of $f$. Note that by Cauchy-Schwarz inequality,
\begin{align*}
    \|f * f - 1\|_\infty = \|(f-1)*(f-1)\|_\infty \leq \|f-1\|_2^2  = \mathsf{S}(f).
\end{align*}
Therefore, $0 \leq f * f  \leq 1 + \mathsf{S}(f)$, and hence from \eqref{eq: refined lower bound for S(f;f)},
\begin{align*}
    D(f * f) \geq r(1 + \mathsf{S}(f)) \mathsf{S}(f; f) = \frac{\Phi(1 + \mathsf{S}(f))}{(\mathsf{S}(f))^2} \cdot\mathsf{S}(f;f) \geq \kappa_{d,s}\Phi(1 + \mathsf{S}(f))\left(\frac{\mathsf{S}(f)}{E_s(f)}\right)^\alpha.
\end{align*}
Recall from \cref{lemma: comparison between relative entropy and spectral energy} (i) that $D(f) \leq \log (1 + \mathsf{S}(f))$, by monotonicity of $\Phi$ on $[1, \infty)$,
\begin{align*}
    \Phi(1 + \mathsf{S}(f)) & \geq \Phi(e^{D(f)}) = e^{D(f)}(D(f) - 1) +1 \\
    & = \int_0^{D(f)} te^t dt \geq \int_0^{D(f)} t dt = \frac{(D(f))^2}{2}.
\end{align*}
Also, it is clear from \cref{lemma: comparison between relative entropy and spectral energy}  (i) that $\mathsf{S}(f) \geq D(f)$. Therefore, we have
\begin{align*}
    D(f * f) \geq \kappa_{d,s} \frac{(D(f))^2}{2} \left( \frac{\mathsf{S}(f)}{E_s(f)}\right)^\alpha \geq\kappa_{d,s} \frac{(D(f))^2}{2} \left( \frac{D(f)}{E_s(f)}\right)^\alpha = \frac{\kappa_{d,s}}{2} \cdot \frac{(D(f))^{2+\alpha}}{(E_s(f))^\alpha}.
\end{align*}

\subsection*{Optimality of the exponent}
We first solve a spectral optimization problem that characterize the minimum spectral concentration under a prescribed normalized Sobolev energy budget. We then construct a family of densities that the corresponding relative entropies attain the asymptotic order of the lower bound. Finally, we establish the optimality of the exponent with the same construction.

\subsubsection*{Spectral optimization}
For a prescribed Sobolev energy budget $\nu \geq 1$, define the spectral optimization problem
\begin{align}
    \Psi_{d,s}(\nu) \triangleq \inf\left\{ \sum_{0 \neq k \in \mathbb{Z}^d} p^2(k) : p(k) \geq 0, \sum_{0 \neq k \in \mathbb{Z}^d} p(k) = 1, \sum_{0 \neq k \in \mathbb{Z}^d} |k|_2^{2s} p(k) \leq \nu\right\}. \label{eq: spectral optimization problem}
\end{align}
We aim to show that the optimal value $\Psi_{d,s}(\nu)$ is proportion to $\nu^{-\alpha}$, where $\alpha = d/2s$.
\begin{claim} \label{claim: spectral optimization}
    For $\nu \geq 1$, let $\Psi_{d,s}(\nu)$ be defined as in \eqref{eq: spectral optimization problem}. Then
    \begin{align}
        \Psi_{d,s}(\nu) \sim c_{d,s} \nu^{-\alpha}, \qquad c_{d,s} \triangleq \frac{2(\alpha + 1)\alpha^\alpha}{v_d(\alpha+2)^{\alpha+1}}, \label{eq: spectral optimization claim}
    \end{align}
    where the asymptotic relation is with respect to $\nu \to \infty$, and $v_d = \pi^{d/2}/\Gamma(d/2+1)$ denotes the volume of the Euclidean unit ball in $\mathbb{R}^d$.
\end{claim}

\begin{proof}[Proof of \cref{claim: spectral optimization}]
    Define the truncated spectral moments for $t > 1$
    \begin{align*}
        Z_1(t) \triangleq \sum_{0 \neq k \in \mathbb{Z}^d} (t - |k|^{2s})_+, \qquad Z_2(t) \triangleq \sum_{0 \neq k \in \mathbb{Z}^d} [(t-|k|^{2s})_+]^2.
    \end{align*}
    For any distribution $p$ that is feasible for \eqref{eq: spectral optimization problem} and $t > \nu$, by Cauchy-Schwarz inequality,
    \begin{align*}
        t - \nu & \leq t - \sum_{0 \neq k \in \mathbb{Z}^d} |k|_2^{2s} p(k) = \sum_{0 \neq k \in \mathbb{Z}^d} (t - |k|^{2s}) p(k) \leq \sum_{0 \neq k \in \mathbb{Z}^d} (t - |k|_2^{2s})_+ p(k) \\
        & \leq \sqrt{\sum_{0 \neq k \in \mathbb{Z}^d} [(t-|k|_2^{2s})_+]^2}\sqrt{\sum_{0 \neq k \in \mathbb{Z}^d} p^2(k)} = \sqrt{Z_2(t)}\sqrt{\sum_{0 \neq k \in \mathbb{Z}^d} p^2(k)}.
    \end{align*}
    Squaring both sides and rearranging gives a lower bound
    \begin{align}
        \Psi_{d,s}(\nu) \geq (t - \nu)^2 / Z_2(t). \label{eq: spectral optimization lower bound}
    \end{align}
    Note that the equality in the Cauchy-Schwarz step holds if and only if $p(k) \propto (t - |k|_2^{2s})_+$. Combining with the constraint that $p$ is a probability distribution, equality holds when
    \begin{align*}
        p^*(k) = \frac{(t-|k|_2^{2s})_+}{\sum_{0 \neq k'\in \mathbb{Z}^d} (t- |k'|_2^{2s})_+} = \frac{(t-|k|_2^{2s})_+}{Z_1(t)}.
    \end{align*}
    Next, we show that for each $\nu > 1$, there is some $t = t(\nu)$ such that the last constraint in \eqref{eq: spectral optimization problem} is satisfied with equality. First note that
    \begin{align*}
        \sum_{0 \neq k \in \mathbb{Z}^d} |k|_2^{2s} p^*(k) & =  \sum_{0 \neq k \in \mathbb{Z}^d} \frac{|k|_2^{2s} (t - |k|_2^{2s})_+}{Z_1(t)} = \frac{1}{Z_1(t)} \sum_{0 \neq k \in \mathbb{Z}^d} t(t-|k|^{2s})_+ - [(t-|k|_2^{2s})_+]^2 \\
        & = \frac{1}{Z_1(t)}(tZ_1(t) - Z_2(t)) = t - \frac{Z_2(t)}{Z_1(t)}.
    \end{align*}
    Note that the function $t \mapsto t - Z_2(t) / Z_1(t)$ is continuous on $(1, \infty)$. Moreover, it equals 1 for $t > 1$ that is sufficiently close to 1, as the only frequencies with $|k|_2 = 1$ are active. Next, we show that this function diverges to infinity as $t \to \infty$. 
    For each $k$ with $|k|_2^{2s} < t/2$, 
    \begin{align*}
        Z_1(t) = \sum_{0 \neq k \in \mathbb{Z}^d} (t- |k|_2^{2s})_+ \geq \sum_{k\in \mathbb{Z}^d:|k|_2^{2s} \in (0, t/2]} (t-|k|_2^{2s}) \geq \tfrac{t}{2}N(t/2).
    \end{align*}
    Therefore, $p^*(k) \leq t/Z_1(t) \leq \frac{2}{N(\tfrac{t}{2})} \to 0$ for every fixed $k$ as $t \to \infty$. On the other hand, for any finite $K > 1$,
    \begin{align*}
        \sum_{0 \neq k \in \mathbb{Z}^d} |k|_2^{2s} p^*(k) \geq \sum_{k \in \mathbb{Z}^d : |k|_2 > K} |k|_2^{2s} p^*(k) \geq K^{2s}\left(1 -  \sum_{k \in \mathbb{Z}^d: |k|_2 \in (0, K]} p^*(k)\right)
    \end{align*}
    Since $K$ is finite, $\sum_{k \in \mathbb{Z}^d: |k|_2 \in (0,K]} p^*(k) \to 0$ as $t \to \infty$. By arbitrariness of $K$,
    \begin{align*}
        \liminf_{t \to \infty} \sum_{0 \neq k \in \mathbb{Z}^d} |k|_2^{2s}p^*(k) \geq \lim_{t \to \infty} K^{2s}(1 - o(1)) \implies \lim_{t \to \infty} \sum_{0 \neq k \in \mathbb{Z}^d} |k|_2^{2s} p^*(k) = \infty.
    \end{align*}
    Combining the fact that the function is (i) continuous, (ii) equals 1 in some neighborhood of 1, and (iii) diverges to infinity as $t \to \infty$, applying IVT gives, for any $\nu > 1$, there is a $t^* > 1$ such that $t^* - Z_2(t^*) / Z_1(t^*) = \nu$. For such choice of $t^*$,
    \begin{align*}
        \sum_{0 \neq k \in \mathbb{Z}^d} (p^*(k))^2 & = \sum_{0 \neq k \in \mathbb{Z}^d} \frac{[(t^* - |k|_2^{2s})_+]^2}{(Z_1(t^*))^2} = \frac{Z_2(t^*)}{(Z_1(t^*))^2} = \frac{(t^* - \nu)^2}{Z_2(t^*)}
    \end{align*}
    as we have chosen $t^*$ such that $t^* - \nu = \frac{Z_2(t^*)}{Z_1(t^*)}$. Therefore, combining with \eqref{eq: spectral optimization lower bound} yields $\Psi_{d,s}(\nu) = Z_2(t^*) / (Z_1(t^*))^2$. Therefore, it suffices to investigate the order of $Z_1(t^*)$ and $Z_2(t^*)$, respectively, as $\nu \to \infty$. Write $t = t^*$ for clarity. Recall that $v_d \triangleq \pi^{d/2} / \Gamma(d/2+1)$ is the volume of the Euclidean unit ball in $\mathbb{R}^d$, then $N(u) \sim v_d(u^{1/2s})^d = v_du^\alpha$. Also,
    \begin{align*}
        Z_1(t) & = \sum_{0 \neq k \in \mathbb{Z}^d} \int_0^{t} \mathbbm{1}\{|k|_2^{2s} \leq u\} du = \int_0^{t} N(u) du \\
        & \sim \int_0^{t} v_d u^\alpha du = v_d \frac{t^{\alpha+1}}{\alpha + 1}, \\
        Z_2(t) & = \sum_{0 \neq k \in \mathbb{Z}^d} \int_0^{t} 2(t-u) \mathbbm{1}\{|k|_2^{2s} \leq u\} du = 2 \int_0^{t} (t-u) N(u) du \\
        & \sim 2v_d \left(t \int_0^{t} u^\alpha du - \int_0^{t} u^{\alpha + 1} du \right) = 2v_d \frac{t^{\alpha+2}}{(\alpha + 1)(\alpha + 2)}.
    \end{align*}
    Recall that our choice of $t$ also depends on $\nu$, we determine the order of $t$.
    \begin{align}
        \nu = t - \frac{Z_2(t)}{Z_1(t)} \sim t - \frac{2v_d t^{\alpha+2}}{(\alpha+1)(\alpha+2)}\cdot \frac{\alpha+1}{v_dt^{\alpha+1}} = t - \frac{2t}{\alpha+2} = \frac{\alpha}{\alpha+2}t + o(t). \label{eq: order of t}
    \end{align} 
    In other words, $t \sim \frac{\alpha+2}{\alpha}\nu$. Combining above, we have
    \begin{align*}
        \Psi_{d,s}(\nu) & = \frac{Z_2(t)}{(Z_1(t))^2} \sim \frac{2v_d t^{\alpha+2}}{(\alpha+1)(\alpha+2)}\cdot \frac{(\alpha+1)^2}{v_d^2t^{2\alpha+2}} \\
        & = \frac{2(\alpha + 1)}{v_d(\alpha+2)}t^{-\alpha} \sim \frac{2(\alpha + 1)}{v_d(\alpha+2)} \left( \frac{\alpha+2}{\alpha}\nu\right)^{-\alpha} \\
        & = \frac{2(\alpha+1)\alpha^\alpha}{v_d(\alpha+2)^{\alpha+1}}\nu^{-\alpha} = c_{d,s} \nu^{-\alpha},
    \end{align*}
    where $c_{d,s}$ is defined as in \eqref{eq: spectral optimization claim}.
\end{proof}

\subsubsection*{Density construction}
Fix a Sobolev radius $L > 0$, and $\varepsilon > 0$ be the prescribed input spectral energy. Let $\nu = L^2/\varepsilon > 1$ be the Sobolev energy budget and let $p^*(k)$ be an optimizer that attains the spectral optimization problem in \cref{eq: spectral optimization problem}. We aim to construct a density $f_\varepsilon$ with $|\widehat{f}_\varepsilon(k)|^2 = \varepsilon p^*(k)$ for each $0 \neq k \in \mathbb{Z}^d$. 

Note that the optimal distribution $p^*$ is always symmetric in the sense that $p^*(k) = p^*(-k)$ and has finite support by our construction. Let $\mathcal R$ be the finite set that contains one representative from each active frequency pair $\{-k, k\}$. Let $\{\xi_k\}_{k \in \mathcal R}$ be i.i.d. $\mathrm{Unif}\{-1, +1\}$, and define the polynomial
\begin{align}
    u_\varepsilon(x) = \sum_{k \in \mathcal R} 2\sqrt{\varepsilon p^*(k)} \xi_k \cos(2\pi \langle k,x\rangle). \label{eq: random polynomial}
\end{align}
Writing $2\cos(2\pi \langle k,x\rangle) = e^{2\pi i \langle k,x\rangle} + e^{-2\pi i \langle k, x\rangle}$, the coefficients at $k$ and $-k$ equal $\sqrt{\varepsilon p^*(k)} \xi_k$. Then $\widehat{u}_\varepsilon(0) = 0$, $|\widehat{u}_\varepsilon(k)|^2 = \varepsilon p^*(k)$, and hence
\begin{align*}
    \|u_\varepsilon\|_2^2 = \sum_{k \in \mathbb{Z}^d} |\widehat{u}_\varepsilon(k)|^2 = \varepsilon \sum_{0 \neq k \in \mathbb{Z}^d} p^*(k) = \varepsilon.
\end{align*}
Next, we show that there exists an assignment of $\{\xi_k\}_k$ such that $1 + u_\varepsilon$ is non-negative on that realization. For a fixed $x \in \mathbb{T}^d$, the sum of the squared coefficients in the polynomial $u_\varepsilon$ is at most
\begin{align*}
    \sum_{k \in \mathcal R} (2\sqrt{\varepsilon p^*(k)}\xi_k \cos(2\pi \langle k,x\rangle)^2 = 4\varepsilon \sum_{k \in \mathcal R} p^*(k) \cos^2(2\pi \langle k,x\rangle) \leq 4\varepsilon \cdot \tfrac{1}{2} = 2\varepsilon.
\end{align*}
Fix some $v > 0$. Then for any $\lambda > 0$, by sub-Gaussianity of independent Rademacher and Markov inequality, we have
\begin{align*}
    \Pr(u_{\varepsilon}(x) > v) & = \Pr(e^{\lambda u_\varepsilon(x)} > e^{\lambda v}) \leq e^{-\lambda v} \mathbb{E} [e^{\lambda u_\varepsilon(x)} ] \\
    & \leq e^{-\lambda v} \prod_{k \in \mathcal R} \exp\left( 2 \lambda^2 \varepsilon p^*(k) \cos^2(2\pi \langle k,x\rangle)\right) \\
    & = e^{-\lambda v}  \exp\left( 2 \lambda^2 \varepsilon\sum_{k \in \mathcal R} p^*(k) \cos^2(2\pi \langle k,x\rangle)\right) \\
    & \leq \exp(-\lambda v + \lambda^2\varepsilon).
\end{align*}
Since this is true for any $\lambda > 0$, optimizing over $\lambda$ gives $\Pr(u_\varepsilon(x) > v) \leq \exp(-v^2/4\varepsilon)$. Analogously, $\Pr(u_\varepsilon(x) < -v) \leq \exp(-v^2/4\varepsilon)$ so we have
\begin{align*}
    \Pr(|u_\varepsilon(x)| > v) \leq 2 \exp\left(-\tfrac{v^2}{4\varepsilon}\right).
\end{align*}
Next, let $T_\varepsilon = t^{1/2s}$ be the cutoff where $p^*(k) = 0$ whenever $|k|_2 \geq T_\varepsilon$. Let $J = \lceil 4 \pi d T_\varepsilon\rceil$, and let $\mathcal G$ be a regular\footnote{The grid is regular in the sense that each coordinate axis is discretized into $J$ equally spaced points with spacing $1/J$.} grid on $\mathbb{T}^d$ with $J$ points on each coordinate. Since $|\mathcal G| = J^d$, by a union bound,
\begin{align*}
    \Pr\left(\max_{y \in \mathcal G} |u_\varepsilon(y)| > v\right) \leq \sum_{y \in \mathcal G} \Pr(|u_\varepsilon(y)| >v) \leq 2J^d \exp\left(-\tfrac{v^2}{4\varepsilon}\right).
\end{align*}
Choosing $v = 2\sqrt{\varepsilon \log (4J^d)}$, then $\Pr(\max_{y \in \mathcal G} |u_\varepsilon(y)| \leq v) \geq 1/2 > 0$. Therefore, there exists some realization of $\{\xi_k\}_k$ such that $\max_{y \in\mathcal G} |u_\varepsilon(y)| \leq 2\sqrt{\varepsilon \log (4J^d)}$. Fix such realization of random signs, applying Bernstein's inequality for trigonometric polynomials \cite{totik2012bernstein}, $\|\partial_j u_\varepsilon\|_\infty \leq 2\pi T_\varepsilon\|u_\varepsilon\|_\infty$. For each $x \in \mathbb{T}^d$, let $y= y_x \in \mathcal G$ be the nearest grid point\footnote{Assume there is deterministic tie-breaking rule, which does not affect our analysis.}, then
\begin{align*}
    |u_\varepsilon(x) - u_\varepsilon(y)| \leq \sum_{j=1}^d \|\partial_j u_\varepsilon\|_\infty |x_j - y_j| \leq \frac{1}{2J}\sum_{j=1}^d 2\pi T_\varepsilon \|u_\varepsilon\|_\infty = \frac{\pi d T_\varepsilon}{J} \|u_\varepsilon\|_\infty \leq \frac{1}{4}\|u_\varepsilon\|_\infty.
\end{align*}
So by triangle inequality, $|u_\varepsilon(x)| \leq 2 \sqrt{\varepsilon\log(4J^d)} + \frac{\|u_\varepsilon\|_\infty}{4}$ for all $x \in \mathbb{T}^d$. Recall from \eqref{eq: order of t} that $t \sim \tfrac{\alpha+2}{\alpha}\nu$, 
\begin{align*}
    J \asymp T_\varepsilon= t^{1/2s} \sim \left(\frac{\alpha+2}{\alpha}\cdot \frac{L^2}{\varepsilon}\right)^{1/2s} \asymp \varepsilon^{-1/2s},
\end{align*}
taking supremum over all $x \in \mathbb{T}^d$ and rearranging the terms give
\begin{align*}
    \|u_\varepsilon\|_\infty \lesssim \sqrt{\varepsilon\log(\varepsilon^{-d/2s})} = O(\sqrt{\varepsilon\log(1/\varepsilon)}) \to 0
\end{align*}
as $\varepsilon \downarrow 0$. Therefore, for sufficiently small $\varepsilon$, $\|u_\varepsilon\|_\infty < 1$. Set $f_\varepsilon \triangleq 1 + u_\varepsilon$, which is non-negative for sufficiently small $\varepsilon$. Since $u_\varepsilon$ has mean-zero, $f_\varepsilon$ is a density. Moreover, for $k \neq 0$, $|\widehat{f}_\varepsilon(k)|^2 = |\widehat{u}_\varepsilon(k)|^2 = \varepsilon p^*(k)$ as desired, and it follows that $f_\varepsilon$ satisfies
\begin{align*}
    \mathsf{S}(f_\varepsilon) = \sum_{0 \neq k \in \mathbb{Z}^d} \varepsilon p^*(k) = \varepsilon,\qquad E_s(f_\varepsilon) = \sum_{0 \neq k \in \mathbb{Z}^d} |k|_2^{2s} \varepsilon p^*(k) = \varepsilon\nu = L^2. \\
    \mathsf{S}(f_\varepsilon; f_\varepsilon) = \sum_{0 \neq k \in \mathbb{Z}^d} (\varepsilon p^*(k))^2 = \varepsilon^2 \Psi_{d,s}(\nu) \sim \varepsilon^2 \cdot c_{d,s} \cdot \nu^{-\alpha} = \frac{c_{d,s}}{L^{2\alpha}} \varepsilon^{2+\alpha}.
\end{align*}
Since $\|f_\varepsilon - 1\|_\infty = \|u_\varepsilon\|_\infty \to 0$, $D(f_\varepsilon) \sim \frac{1}{2}\mathsf{S}(f_\varepsilon) = \frac{\varepsilon}{2}$. On the other hand, by Cauchy-Schwarz inequality,
\begin{align*}
    \|f_\varepsilon * f_\varepsilon -1\|_\infty = \|(f_\varepsilon-1)*(f_\varepsilon -1)\|_\infty = \|u_\varepsilon*u_\varepsilon\|_\infty \leq \|u_\varepsilon\|_2^2 = \varepsilon \to 0.
\end{align*}
So by \cref{lemma: comparison between relative entropy and spectral energy} (iii),
\begin{align*}
    D(f_\varepsilon * f_\varepsilon) \sim \frac{1}{2}\mathsf{S}(f_\varepsilon; f_\varepsilon) = \frac{\varepsilon^2}{2}\Psi_{d,s}\left(\frac{L^2}{\varepsilon}\right) \sim \frac{c_{d,s}}{2L^{2\alpha}} \varepsilon^{2+\alpha} \sim \frac{2^{1+\alpha} c_{d,s}}{L^{2\alpha}} (D(f))^{2+\alpha}.
\end{align*}

\subsubsection*{Asymptotic optimality}
Finally, we show that the exponent $2+\alpha$ in \eqref{eq: Sobolev RREI} is optimal. In particular, suppose there is constant $C > 0$, independent of $f$, and $\alpha' < 2 + \alpha$ such that 
\begin{align*}
    D(f * f) \geq C(D(f))^{\alpha'}
\end{align*}
for all $f$ with $E_s(f) \leq L^2$. Then for the family of $f_\varepsilon$ constructed above, we must have
\begin{align*}
    C \leq \frac{D(f_\varepsilon * f_\varepsilon)}{D(f_\varepsilon)^{\alpha'}} \sim \frac{2^{1+\alpha}c_{d,s}}{L^{2\alpha}} (D(f_\varepsilon))^{2+\alpha - \alpha'} \to 0
\end{align*}
as $\varepsilon\downarrow 0$. Hence, the exponent $2+\alpha$ is optimal for a strictly positive coefficient.

\section[]{Proof of \cref{cor: sharp asymptotic Sobolev RREI}} \label{app: proof of sharp Sobolev}
We first derive a lower bound for $D(f*f) / (D(f))^{2+\alpha}$, then establish a matching upper bound with the family of densities constructed in \cref{app: proof of Sobolev RREI}. Let $f \in \mathcal H_{d,s,L}(\delta)$. Since $s > d/2$, by Cauchy-Schwarz inequality and $E_s(f) \leq L^2$ imply $\sum_{0 \neq k \in \mathbb{Z}^d} |\widehat{f}(k)| < \infty$, so the Fourier series of $f$ converges absolutely and uniformly to $f$\footnote{More specifically, the Fourier series of $f$ converges absolutely and uniformly to a continuous representative of $f$, as we regard $L^2$ functions as equivalence classes.}. First note that for every frequency cutoff $T > 0$, by triangle inequality,
\begin{align*}
    \|f - 1\|_\infty &\leq \sum_{0 \neq k \in \mathbb{Z}^d} |\widehat{f}(k)| = \sum_{k \in \mathbb{Z}^d: |k| \in (0, T]}  |\widehat{f}(k)| +  \sum_{k \in \mathbb{Z}^d: |k| > T}  |\widehat{f}(k)| \\
    & \overset{\mathrm{(a)}}{\leq}  \sum_{k \in \mathbb{Z}^d: |k| \in (0, T]} \sqrt{2\delta} + \sqrt{\sum_{k \in \mathbb{Z}^d: |k| > T} |k|^{-2s}} \underbrace{\sqrt{\sum_{k \in \mathbb{Z}^d: |k| > T} |k|^{2s} |\widehat{f}(k)|^2}}_{\leq \sqrt{E_s(f)}}\\
    & \leq N(T^{2s})\sqrt{2\delta} + L \sqrt{\sum_{k \in \mathbb{Z}^d: |k| > T} |k|^{-2s}},
\end{align*}
where the first term in (a) follows from Pinsker's inequality, and the second term in (a) follows from Cauchy-Schwarz inequality. Consequently, taking $\delta \downarrow 0$ gives
\begin{align*}
    \limsup_{\delta \downarrow 0} \sup_{f \in \mathcal H_{d,s,L}(\delta)} \|f-1\|_\infty \leq L \sqrt{\sum_{k \in \mathbb{Z}^d: |k| > T} |k|^{-2s}}.
\end{align*}
Note that the summation $\sum_{k \in \mathbb{Z}^d: |k| > T} |k|^{-2s} < \infty$ if and only if $s > d/2$, so the tail of the sequence $|k|^{-2s}$ must vanish. Taking $T \to \infty$ gives
\begin{align*}
    \lim_{\delta \downarrow 0}\sup_{f \in\mathcal H_{d,s,L}(\delta)} \|f-1\|_\infty = 0.
\end{align*}
as $\delta \downarrow 0$. For $f \in \mathcal H_{d,s,L}(\delta)$, let $p_f(k) = \frac{|\widehat{f}(k)|^2}{\mathsf{S}(f)}$ for $0 \neq k \in \mathbb{Z}^d$, which is a probability distribution on $\mathbb{Z}^d \setminus \{0\}$. Then
\begin{align*}
    \sum_{0 \neq k \in \mathbb{Z}^d} |k|^{2s} p_f(k) = \frac{E_s(f)}{\mathsf{S}(f)} \leq \frac{L^2}{\mathsf{S}(f)}.
\end{align*}
By the definition of $\Psi_{d,s}$ in \eqref{eq: spectral optimization problem},
\begin{align*}
    \mathsf{S}(f;f) & = \frac{\mathsf{S}(f;f)}{(\mathsf{S}(f))^2} \cdot (\mathsf{S}(f))^2 = (\mathsf{S}(f))^2\sum_{0 \neq k \in \mathbb{Z}^d}\frac{|\widehat{f}(k)|^4}{(\mathsf{S}(f))^2} \\
    & \geq (\mathsf{S}(f))^2 \Psi_{d,s}\left( \frac{L^2}{\mathsf{S}(f)}\right)= (c_{d,s} + o(1)) \frac{(\mathsf{S}(f))^{2+\alpha}}{L^{2\alpha}} \label{eq: tight estimate of S(f;f)}
\end{align*}
Recall from \cref{lemma: comparison between relative entropy and spectral energy} (iii), $\mathsf{S}(f) \sim 2D(f) \to 0$, combining above yields 
\begin{align*}
    \frac{D(f*f)}{(D(f))^{2+\alpha}} = \frac{\tfrac{1}{2}\mathsf{S}(f;f)}{\left(\tfrac{1}{2}\mathsf{S}(f)\right)^{2+\alpha}}(1 + o(1)) \geq \frac{2^{1+\alpha} c_{d,s}}{L^{2\alpha}}(1 + o(1)),
\end{align*}
where the $o(1)$ is uniform over all admissible $f \in \mathcal H_{d,s,L}(\delta)$. Therefore, taking $\delta \downarrow 0$ gives the lower bound
\begin{align*}
    \liminf_{\delta \downarrow 0} \inf_{f \in \mathcal H_{d,s,L}(\delta)} \frac{D(f*f)}{(D(f))^{2+\alpha}} \geq \frac{2^{1+\alpha} c_{d,s}}{L^{2\alpha}}.
\end{align*}

For the upper bound, recall the family of densities $f_\varepsilon = 1 + u_\varepsilon$ defined as in \eqref{eq: random polynomial}. Take $\varepsilon = 2\delta( 1 + \delta^{1/4})$. Recall that $\|u_\varepsilon\|_\infty =O(\sqrt{\varepsilon\log(1/\varepsilon)}) = o(\delta^{1/4})$,
\begin{align*}
    D(f_\varepsilon) = \frac{\varepsilon}{2}(1 + O(\|u_\varepsilon\|_\infty)) = \delta (1 + \delta^{1/4} + o(\delta^{1/4})) > \delta
\end{align*}
for sufficiently small $\delta$. However, by continuity of $\lambda \mapsto D(1 + \lambda u_\varepsilon)$ and IVT, there exists some $\lambda_\delta \in(0,1)$ such that $g_\delta \triangleq 1 + \lambda_{\delta} u_\varepsilon$ satisfies $D(g_\delta) = \delta$. Moreover, by \cref{lemma: comparison between relative entropy and spectral energy} (iii), $\delta \sim \lambda_\delta^2 \varepsilon/2$, which implies $\lambda_\delta \to 1$ as $\delta \downarrow 0$. Also, 
\begin{align*}
    E_s(g_\delta) = \lambda_\delta^2 E_s(f_\varepsilon) = \lambda_\delta^2 L^2 \leq L^2,
\end{align*}
implies that $g_\delta \in \mathcal H_{d,s,L}(\delta)$. Now note that
\begin{align*}
    \mathsf{S}(g_\delta; g_\delta) & =\sum_{0 \neq k\in\mathbb{Z}^d} |\widehat{g}_\delta(k)|^4 = \lambda_\delta^4\sum_{0 \neq k\in\mathbb{Z}^d}|\widehat{f}_\varepsilon(k)|^4 = \lambda_\delta^4 \mathsf{S}(f_\varepsilon;f_\varepsilon).
\end{align*}
Since $\|g_\delta- 1\|_\infty = \lambda_\delta \|u_\varepsilon\|_\infty \to 0$, we also have $\|g_\delta * g_\delta - 1\|_\infty \to 0$. Then again by \cref{lemma: comparison between relative entropy and spectral energy} (iii), 
\begin{align*}
    D(g_\delta * g_\delta) & \sim \frac{1}{2}\mathsf{S}(g_\delta; g_\delta) = \frac{\lambda_\delta^4}{2} \mathsf{S}(f_\varepsilon; f_\varepsilon) \\
    & \sim \frac{\lambda_\delta^4c_{d,s}}{2L^{2\alpha}} \varepsilon^{2+\alpha} \sim \frac{2^{1+\alpha} c_{d,s}}{L^{2\alpha}} \delta_{2+\alpha},
\end{align*}
where the last relation follows from $\lambda_\delta \to 1$ and $\varepsilon \sim 2\delta$. Combining above, we have
\begin{align*}
    \limsup_{\delta\downarrow 0} \inf_{f \in \mathcal H_{d,s,L}(\delta)} \frac{D(f*f)}{(D(f))^{2+\alpha}} \leq \lim_{\delta \downarrow 0} \frac{D(g_\delta * g_\delta)}{\delta^{2+\alpha}} = \frac{2^{1+\alpha} c_{d,s}}{L^{2\alpha}}.
\end{align*}
Combining the lower and upper bound demonstrates the sharpness of the coefficient.

\section[]{Proof of \cref{thm: impossiblity of unrestricted RREI} and Discussion on \cref{remark: general}} \label{app: proof of impossiblity}

Before proving \cref{thm: impossiblity of unrestricted RREI}, we briefly discuss the impossibility of unrestricted RREI for different inputs. Let $\rho_1, \rho_2 \in (0,1)$. Consider $f, g$ on $\mathbb{T}$ defined by 
\begin{align*}
    f(x) \triangleq 1 + \rho_1 \cos(2\pi x), \qquad g(x) \triangleq 1 + \rho_2 \cos(4\pi x).
\end{align*}
Since they have disjoint non-trivial Fourier support, $\eta(f; g) = 0$. Therefore, $f * g$ is the Haar density almost everywhere and hence $D(f * g) = 0$. On the other hand,
\begin{align*}
    D(f) = 1 - \sqrt{1-\rho_1^2} + \log \left(\frac{1+\sqrt{1-\rho_1^2}}{2}\right) > 0, \\
    D(g)= 1 - \sqrt{1-\rho_2^2} + \log \left(\frac{1+\sqrt{1-\rho_2^2}}{2}\right) > 0.
\end{align*}
Therefore, even both $D(f), D(g) > 0$, it is still possible that $D(f * g) = 0$. In the following, we focus on the more interesting case, when the inputs are identical.

Now we prove \cref{thm: impossiblity of unrestricted RREI}. Since the Haar measure on an infinite compact metrizable Abelian group is non-atomic, we can partition $G$ into $2N$ measurable sets $\{A_j\}_{j=1}^N$, $\{B_j\}_{j=1}^N$ such that $\mu_G(A_j) = 1/2N = \mu_G(B_j)$ for all $j \in [N]$. For each $j \in [N]$, define $h_j \triangleq \mathbbm{1}_{A_j} - \mathbbm{1}_{B_j}$, and let $\xi_1,\ldots, \xi_N$ be i.i.d. $\mathrm{Unif}\{-1, +1\}$. Set $u_N = \sum_{j=1}^N h_j \cdot \xi_j$, then it is clear that $u_N(x) \in \{-1,+1\}$ for all $x \in G$, and 
\begin{align*}
    \mu_G(\{x : u_N(x)= -1\}) = \frac{1}{2} = \mu_G(\{x: u_N(x)= +1\}).
\end{align*}
It is clear that $u_N$ has mean-zero, $\|u_N\|_\infty = 1$, and $\|u_N\|_2 = 1$. Then $1 + \frac{u_N}{2}$ is a density with
\begin{align*}
    D\left(1 + \frac{u_N}{2}\right) = \frac{3}{4}\log 3 - \log 2.
\end{align*}

Now we analyze the $h_j$. Since $|h_j| = \mathbbm{1}_{A_j \cup B_j}$, 
\begin{align*}
    \|h_j\|_1 & = \int_G |h_j| d\mu_G = \int_{A_j \cup B_j} 1 d\mu_G = \frac{1}{N}, \\
    \|h_j\|_2^2 & = \int_G |h_j|^2 d\mu_G = \int_{A_j \cup B_j} 1 \mu_G = \frac{1}{N}.
\end{align*}
Then by Young's inequality, $\|h_i * h_j\|_2^2 \leq \|h_i\|_1^2 \|h_j\|_2^2 = N^{-3}$ for all $i,j \in [N]$. Next, expanding $u_N * u_N$ and using $\xi_j^2 = 1$, we have
\begin{align*}
    u_N * u_N & = \sum_{i,j=1}^N \xi_i \xi_j (h_i * h_j) = \sum_{j=1}^N h_j * h_j + 2 \sum_{i < j} \xi_i \xi_j (h_i * h_j).
\end{align*}
Recall that $\{\xi_j\}_{j=1}^N$ are all independent. For $i < j$, $\mathbb{E}[\xi_i\xi_j] = 0$ , and for $i < j, i' < j'$, $\mathbb{E}[\xi_i \xi_j \xi_{i'} \xi_{j'}] = \mathbbm{1}\{(i,j) = (i',j')\}$. So
\begin{align*}
    \mathbb{E}\|u_N * u_N\|_2^2 & = \left\|\sum_{j=1}^N h_j * h_j\right\|_2^2 + 4 \sum_{i<j, i'<j'} \mathbb{E}[\xi_i\xi_j \xi_{i'}\xi_{j'}] \langle h_i * h_j , h_{i'} * h_{j'}\rangle \\
    & \leq N \sum_{j=1}^N \|h_j * h_j\|_2^2 + 4 \sum_{i <j} \|h_i * h_j\|_2^2 = N^{-1} + 4N^{-3} \binom{N}{2} = \frac{3N-2}{N^2},
\end{align*}
where the crossover term vanishes as $\mathbb{E}[\xi_i\xi_j] = 0$ for $i < j$. Therefore, there exists some assignment of $\{\xi_j\}_{j=1}^N$ such that $\|u_N * u_N\|_2^2 \leq \frac{3N-2}{N^2}$. In the following, fix such assignment.

For $\rho \in [0,1/2]$, the function $\rho \mapsto D(1 + \rho u_N)$ is continuous with $D(1) = 0$ and $D(1 + \tfrac{1}{2}u_N) = (3/4) \log 3 - \log 2$. Therefore, for each $\delta \in (0, (3/4)\log 3- \log 2)$, there is some $\rho_N$ such that $D(1 + \rho_N u_N) = \delta$ by IVT. Let $f_N = 1 + \rho_N u_N$, which is a density with $D(f_N) = \delta$. Since $u_N \in [-1,1]$, $f_N* f_N = 1 + \rho_N^2(u_N * u_N)\in [3/4, 5/4]$. Then by \cref{lemma: comparison between relative entropy and spectral energy} (ii), 
\begin{align*}
    D(f_N * f_N) & \leq r\left(\frac{3}{4}\right)  \mathsf{S}(f_N; f_N) = r\left(\frac{3}{4}\right) \|\rho_N u_N * \rho_N u_N\|_2^2 \\
    & = r\left(\frac{3}{4}\right) \rho_N^4 \|u_N * u_N\|_2^2 \leq r\left(\frac{3}{4}\right) \cdot\frac{1}{16}\cdot \frac{3N-2}{N^2} \\
    & = \Phi\left(\frac{3}{4}\right) \cdot \frac{3N-2}{N^2} = O(N^{-1}). 
\end{align*}
So $D(f_N * f_N) \to 0$ as $N \to \infty$ while $D(f_N) = \delta$ for all $N$, illustrating the impossibility of a non-trivial RREI only based on $D(f)$.

Next, we discuss the generalization as stated in \cref{remark: general}. Fix $b \in (0,1)$. let $\{\varphi_j\}{j\in\mathbb{N}}$ be a sequence of continuous, non-negative identity approximation with $\int_G \varphi_j d\mu_G = 1$ for all $ j \in \mathbb{N}$. Set $\widetilde{u}_{N,j} \triangleq u_N * \varphi_j$ for each $j, N$. Then for each fixed $N$, $\{\widetilde{u}_{N,j}\}_{j \in \mathbb{N}}$ are continuous and have mean-zero. Further, $\|\widetilde{u}_{N,j}\|_\infty \leq 1$ and converge to $u_N$ to $L^1$. Applying Young's inequality gives
\begin{align*}
    \|\widetilde{u}_{N,j} * \widetilde{u}_{N,j}\|_2 \leq \|u_N * u_N \|_2 \|\varphi_j * \varphi_j\|_1 \leq \|u_N * u_N\|_2.
\end{align*}
Since $t \mapsto  t \log t$ is Lipschitz on $[1-b, 1+b]$ and $\widetilde{u}_{N,j} \to u_N$ in $L^1$, we have
\begin{align*}
    \lim_{j \to \infty} D(1 + b\widetilde{u}_{N,j}) = D(1 + bu_N) = \frac{1+b}{2}\log (1 + b) + \frac{1-b}{2}\log(1-b) \triangleq \widetilde{b}. 
\end{align*}
For any fixed $\delta \in (0,\widetilde{b})$, choose sufficiently large $j$ such that $D(1 + b\widetilde{u}_{N,j}) > \delta$. By continuity and IVT, we can find some $\rho \in (0,b)$ such that $D(1 + \rho \widetilde{u}_{N,j}) = \delta$. Define $f_N = 1 + \rho \widetilde{u}_{N,j}$, then $f_N$ is continuous and $f_N \in [1-b,1+b]$. Since $f_N * f_N = 1+ \rho^2(\widetilde{u}_{N,j} * \widetilde{u}_{N,j}) \geq 1 - b^2$, by the convolution bound and \cref{lemma: comparison between relative entropy and spectral energy} (ii) give
\begin{align*}
    D(f_N * f_N) \leq \Phi(1-b^2) \cdot \frac{3N-2}{N^2} = O(N^{-1}).
\end{align*}

\bibliographystyle{IEEEtran}
\bibliography{references}

@inproceedings{jog2017convolution,
  title={A convolution inequality for entropy over {Z}2},
  author={Jog, Varun},
  booktitle={2017 IEEE International Symposium on Information Theory (ISIT)},
  pages={3170--3174},
  year={2017},
  organization={IEEE}
}

@book{rudin1962fourier,
  title={Fourier analysis on groups},
  author={Rudin, Walter and others},
  volume={12},
  year={1962},
  publisher={Interscience publishers, New York}
}

@article{stam1959some,
  author  = {Stam, A. J.},
  title   = {Some Inequalities Satisfied by the Quantities of Information of {Fisher} and {Shannon}},
  journal = {Information and Control},
  volume  = {2},
  number  = {2},
  pages   = {101--112},
  year    = {1959},
  doi     = {10.1016/S0019-9958(59)90348-1}
}

@misc{gavalakis2026compact,
  author        = {Gavalakis, Lampros and Kontoyiannis, Ioannis and
                   Sriramu, Sharang M. and Wagner, Aaron},
  title         = {Entropy Power Inequalities in Compact Groups},
  howpublished  = {arXiv:2608.22534},
  year          = {2026},
  eprint        = {2608.22534},
  archivePrefix = {arXiv},
  primaryClass  = {math.PR},
  url           = {https://arxiv.org/abs/2608.22534}
}

@article{johnson2000entropy,
  author  = {Johnson, Oliver and Suhov, Yurii},
  title   = {Entropy and Convergence on Compact Groups},
  journal = {Journal of Theoretical Probability},
  volume  = {13},
  number  = {3},
  pages   = {843--857},
  year    = {2000},
  doi     = {10.1023/A:1007818830500}
}

@article{shannon1948mathematical,
  author  = {Shannon, Claude E.},
  title   = {A mathematical theory of communication},
  journal = {Bell System Technical Journal},
  volume  = {27},
  number  = {4},
  pages   = {623--656},
  year    = {1948},
  doi     = {10.1002/j.1538-7305.1948.tb00917.x}
}

@article{blachman1965convolution,
  author  = {Blachman, N. M.},
  title   = {The convolution inequality for entropy powers},
  journal = {IEEE Transactions on Information Theory},
  volume  = {11},
  number  = {2},
  pages   = {267--271},
  year    = {1965},
  doi     = {10.1109/TIT.1965.1053768}
}

@article{lieb1978proof,
  author  = {Lieb, Elliott H.},
  title   = {Proof of an entropy conjecture of {Wehrl}},
  journal = {Communications in Mathematical Physics},
  volume  = {62},
  number  = {1},
  pages   = {35--41},
  year    = {1978},
  doi     = {10.1007/BF01940328}
}

@article{dembo1991information,
  author  = {Dembo, Amir and Cover, Thomas M. and Thomas, Joy A.},
  title   = {Information theoretic inequalities},
  journal = {IEEE Transactions on Information Theory},
  volume  = {37},
  number  = {6},
  pages   = {1501--1518},
  year    = {1991},
  doi     = {10.1109/18.104312}
}

@article{rioul2017yet,
  author  = {Rioul, Olivier},
  title   = {Yet another proof of the entropy power inequality},
  journal = {IEEE Transactions on Information Theory},
  volume  = {63},
  number  = {6},
  pages   = {3595--3599},
  year    = {2017},
  doi     = {10.1109/TIT.2017.2676093}
}

@article{madiman2018entropy,
  author  = {Madiman, Mokshay and Kontoyiannis, Ioannis},
  title   = {Entropy bounds on {Abelian} groups and the {Ruzsa} divergence},
  journal = {IEEE Transactions on Information Theory},
  volume  = {64},
  number  = {1},
  pages   = {77--92},
  year    = {2018},
  doi     = {10.1109/TIT.2016.2620470}
}

@book{morris1977pontryagin,
  author    = {Morris, Sidney A.},
  title     = {{Pontryagin} Duality and the Structure of Locally Compact Abelian Groups},
  series    = {London Mathematical Society Lecture Note Series},
  number    = {29},
  publisher = {Cambridge University Press},
  year      = {1977},
  doi       = {10.1017/CBO9780511600722}
}

@article{kawada1940probability,
  author  = {Kawada, Y. and It{\^o}, K.},
  title   = {On the probability distribution on a compact group. {I}},
  journal = {Proceedings of the Physico-Mathematical Society of Japan, 3rd Series},
  volume  = {22},
  number  = {12},
  pages   = {977--998},
  year    = {1940},
  doi     = {10.11429/ppmsj1919.22.12_977}
}

@article{stromberg1960probabilities,
  author  = {Stromberg, Karl R.},
  title   = {Probabilities on a compact group},
  journal = {Transactions of the American Mathematical Society},
  volume  = {94},
  number  = {2},
  pages   = {295--309},
  year    = {1960},
  doi     = {10.1090/S0002-9947-1960-0114874-4}
}

@article{harremoes2009maximum,
  author  = {Harremo{\"e}s, Peter},
  title   = {Maximum entropy on compact groups},
  journal = {Entropy},
  volume  = {11},
  number  = {2},
  pages   = {222--237},
  year    = {2009},
  doi     = {10.3390/e11020222}
}

@article{diaconis1986square,
  author  = {Diaconis, Persi and Shahshahani, Mehrdad},
  title   = {On square roots of the uniform distribution on compact groups},
  journal = {Proceedings of the American Mathematical Society},
  volume  = {98},
  number  = {2},
  pages   = {341--348},
  year    = {1986},
  doi     = {10.1090/S0002-9939-1986-0854044-9}
}

@article{aldous1987strong,
  author  = {Aldous, David and Diaconis, Persi},
  title   = {Strong uniform times and finite random walks},
  journal = {Advances in Applied Mathematics},
  volume  = {8},
  number  = {1},
  pages   = {69--97},
  year    = {1987},
  doi     = {10.1016/0196-8858(87)90006-6}
}

@article{bobkov2011dimensional,
  author  = {Bobkov, Sergey G. and Madiman, Mokshay},
  title   = {Dimensional behaviour of entropy and information},
  journal = {Comptes Rendus Math{\'e}matique},
  volume  = {349},
  number  = {3--4},
  pages   = {201--204},
  year    = {2011},
  doi     = {10.1016/j.crma.2011.01.008}
}

@article{bobkov2012reverse,
  author  = {Bobkov, Sergey G. and Madiman, Mokshay},
  title   = {Reverse {Brunn--Minkowski} and reverse entropy power inequalities for convex measures},
  journal = {Journal of Functional Analysis},
  volume  = {262},
  number  = {7},
  pages   = {3309--3339},
  year    = {2012},
  doi     = {10.1016/j.jfa.2012.01.011}
}

@article{milman1986inegalite,
  author  = {Milman, V. D.},
  title   = {In{\'e}galit{\'e} de {Brunn--Minkowski} inverse et applications {\`a} la th{\'e}orie locale des espaces norm{\'e}s},
  journal = {C. R. Acad. Sci. Paris S{\'e}r. I Math.},
  volume  = {302},
  number  = {1},
  pages   = {25--28},
  year    = {1986}
}

@article{cover1994maximum,
  author  = {Cover, Thomas M. and Zhang, Zhen},
  title   = {On the maximum entropy of the sum of two dependent random variables},
  journal = {IEEE Transactions on Information Theory},
  volume  = {40},
  number  = {4},
  pages   = {1244--1246},
  year    = {1994},
  doi     = {10.1109/18.335945}
}

@inproceedings{forney2003role,
  author        = {Forney, Jr., G. David},
  title         = {On the role of {MMSE} estimation in approaching the information-theoretic limits of linear {Gaussian} channels: {Shannon} meets {Wiener}},
  booktitle     = {Proceedings of the 41st Annual Allerton Conference on Communication, Control, and Computing},
  year          = {2003},
  pages         = {430--439},
  archivePrefix = {arXiv},
  eprint        = {cs/0409053}
}

@article{wyner1973theorem,
  author  = {Wyner, Aaron D. and Ziv, Jacob},
  title   = {A theorem on the entropy of certain binary sequences and applications: {Part I}},
  journal = {IEEE Transactions on Information Theory},
  volume  = {19},
  number  = {6},
  pages   = {769--772},
  year    = {1973},
  doi     = {10.1109/TIT.1973.1055107}
}

@article{land2005bounds,
  author  = {Land, Ingmar and Huettinger, Simon and Hoeher, Peter A. and Huber, Johannes B.},
  title   = {Bounds on information combining},
  journal = {IEEE Transactions on Information Theory},
  volume  = {51},
  number  = {2},
  pages   = {612--619},
  year    = {2005},
  doi     = {10.1109/TIT.2004.840883}
}

@article{sason2016divergence,
  author  = {Sason, Igal and Verd{\'u}, Sergio},
  title   = {{$f$}-divergence inequalities},
  journal = {IEEE Transactions on Information Theory},
  volume  = {62},
  number  = {11},
  pages   = {5973--6006},
  year    = {2016},
  doi     = {10.1109/TIT.2016.2603151}
}

@article{Aulbach2004PhaseSpace,
  title     = {Phase-space visualization of a metal--insulator transition},
  author    = {Aulbach, Christian and Wobst, Andr{\'e} and Ingold, Gert-Ludwig and H{\"a}nggi, Peter and Varga, Imre},
  journal   = {New Journal of Physics},
  volume    = {6},
  pages     = {70},
  year      = {2004},
  month     = jul,
  publisher = {IOP Publishing},
  doi       = {10.1088/1367-2630/6/1/070},
  url       = {https://doi.org/10.1088/1367-2630/6/1/070}
}

@article{totik2012bernstein,
  title={Bernstein-type inequalities},
  author={Totik, Vilmos},
  journal={Journal of Approximation Theory},
  volume={164},
  number={10},
  pages={1390--1401},
  year={2012},
  publisher={Elsevier}
}

@book{borthwick2020spectral,
  title={Spectral Theory: Basic Concepts and Applications},
  author={Borthwick, David},
  series={Graduate Texts in Mathematics},
  volume={284},
  publisher={Springer},
  year={2020}
}

\end{document}